\documentclass[10.5pt]{article}
\usepackage{amsfonts}

\makeatletter

\newcommand{\Rmnum}[1]
{\expandafter\@slowromancap\romannumeral#1@}
\makeatother

\usepackage{indentfirst}
\usepackage{mathrsfs}
\usepackage{dsfont}
\usepackage{amssymb}
\usepackage{amsmath}
\usepackage{stmaryrd}
\usepackage{cite}
\usepackage{amsfonts}
\usepackage{amsmath}
\usepackage{graphicx}
\usepackage{algorithm}
\usepackage{algpseudocode}
\usepackage{float}
\usepackage[pdfborder={0 0 0}]{hyperref}
\usepackage{booktabs}

\font\tenbb=msbm10 \font\sevenbb=msbm7 \font\fivebb=msbm5

\newfam\bbfam
\scriptscriptfont\bbfam=\fivebb \textfont\bbfam=\tenbb
\scriptfont\bbfam=\sevenbb

\newtheorem{lemma}{Lemma}[section]
\newtheorem{remark}{Remark}[section]

\newtheorem{theorem}{Theorem}[section]
\newtheorem{corollary}{Corollary}[section]

\newtheorem{definition}{Definition}[section]
\newtheorem{proposition}{Proposition}[section]
\newtheorem{assumption}{Assumption}

\makeatletter
   
   \@addtoreset{equation}{section}
\makeatother
\begin{document}
\title{\bf  Stability Analysis of Continuous-Time Stochastic Model Predictive Control under Sampling Noise}

\author{Hong Qiu\footnote{Corresponding authors: Hong Qiu: qiuhong1003@163.com, hqiu@cauc.edu.cn},  Hongcai Liu \footnote{Hongcai Liu: 18937721753@163.com}
\\
 {\footnotesize\textsl{College of Science, Civil Aviation University of China, Tianjin 300300, P.R. China}}}
\maketitle

\begin{abstract}
This paper investigates the effects of sampling measurement noise on the closed-loop stability and long-run performance of continuous-time stochastic model predictive control systems. At each sampling time, the nonlinear system is approximated by its linearization at the origin, and deterministic Riccati gains are generated by solving finite-horizon stochastic linear-quadratic problems, while the controller resets the linear predictor using noisy measurements. Between two sampling instants, The predictor and the actual system are driven by the same Brownian motion, while the controller applies the control based on the predicted state. For the exact linear system, sufficient conditions for global mean-square practical exponential stability of the closed-loop system are established by exploiting the exponential convergence of the finite-horizon Riccati solutions. Corresponding stability conditions can also be obtained when both the drift and diffusion mismatches of the nonlinear system admit sufficiently small global Lipschitz constants. For systems whose nonlinear remainders satisfy polynomial growth bounds, a stopping-time approach is adopted to estimate the second moments of the actual state prior to exiting the prescribed neighborhood, and upper bounds on the exit probability within the finite horizon are provided. Furthermore, for the exact system, by virtue of the closed second-moment equations and sampling recursions, it is proven that the second moments of the actual state converge to a unique periodic steady state, and the steady-state mean-square error peaks as well as the long-run average quadratic cost are characterized. On this basis, candidate combinations of prediction horizons, sampling intervals, and terminal weights are evaluated and screened offline.

\end{abstract}

\section{Introduction}
Model predictive control (MPC) solves a finite-horizon optimal control problem at each sampling time using the latest measurement and applies the resulting control law until the next sampling time. Its ability to handle multivariable coupling and constraints on states and inputs has led to widespread use in industrial control \cite{qin2003,rawlings2017}. Closed-loop stability requires more than finite-horizon optimality, so the choice of prediction horizon, terminal cost, and feedback implementation is central to MPC stability analysis.

Deterministic MPC has a well-developed stability theory \cite{mayne2000,rawlings2017}. Findeisen et al. \cite{findeisen2004} established robustness results for sampled-data nonlinear MPC under suitable conditions and applied them to observer-based controller design. When a system is subject to persistent random disturbances, the statistics of those disturbances and the stochastic stability of the closed loop must also be considered.

Stochastic model predictive control (SMPC) incorporates disturbance distributions or moment information into prediction and optimization. It typically measures control performance by an expected cost and uses chance constraints to represent limits on states or inputs \cite{mesbah2016,farina2016}. The state measurements available to the controller at sampling times may also be noisy, so the effects of measurement errors on closed-loop performance must be examined.

For discrete-time systems, Cannon et al. \cite{cannon2012} analyzed recursive feasibility and closed-loop mean-square stability of SMPC with noisy observations. Farina et al. \cite{farina2015} studied convergence of the closed-loop state to a neighborhood of the origin under output-feedback MPC. Muntwiler et al. \cite{muntwiler2023} accounted for state estimation uncertainty due to Gaussian measurement noise when handling chance constraints. For continuous-time systems, Brok et al. \cite{brok2018} combined continuous-discrete extended Kalman filtering with nonlinear MPC in a model consisting of a stochastic differential equation and discrete noisy observations. Zhu et al. \cite{zhu2026} studied output-feedback SMPC for nonlinear stochastic sampled-data systems with both measurement noise and sampling errors and estimated the maximum allowable sampling interval.

For a given sampling interval, the effect of measurement error on the closed-loop state also depends on how the controller uses the sampled values. In the continuous-time SMPC method of L\"{u} et al. \cite{lu2025}, the controller resets the auxiliary predictor to the true state at each sampling time and then generates the control input from the predicted state. They used the Riccati equation for the stochastic linear-quadratic (SLQ) problem \cite{yong1999,sun2020} to construct finite-horizon feedback and analyzed the resulting closed-loop stability. In this paper, the predictor is reset using the noisy measurement $Z_k=Y_M(k\tau)+v_k$, so the measurement error affects the plant state through the control input. Even when the prediction model matches the plant exactly, measurement noise can cause the predicted state to differ from the true state immediately after a reset. This discrepancy then affects the evolution of the plant state through the control input. Accordingly, this paper first analyzes closed-loop stability under this reset scheme and then examines the long-run performance of exact linear systems.

The main contributions of this paper are as follows.

1. We derive a closed-loop error model with measurement noise at sampling times and use stochastic Lyapunov methods and moment estimates \cite{mao2007,khasminskii2012} to give sufficient conditions for practical exponential stability in the mean-square sense in the exact linear and small-mismatch cases.

2. For systems with polynomially growing nonlinear terms, we use stopping times and a comparison argument at sampling times to derive a local mean-square estimate and an upper bound on the probability of exit over a finite horizon.

3. For exact linear systems, we use moment equation theory \cite{sarkka2019,damm2004} to derive joint second-moment equations and a recursion at sampling times for the plant state and the prediction error. Using the periodic structure \cite{bolzern1988,bittanti2009}, we characterize the steady-state second moments at sampling times and within sampling intervals, and compute the peak steady-state mean-square error over one period and the long-run average quadratic cost.

Section 2 introduces the SMPC algorithm with measurement noise at sampling times, analyzes practical exponential stability of the closed loop in the mean-square sense, and gives a finite-horizon upper bound on the exit probability in the nonlinear case. Section 3 studies the long-run performance of exact linear systems, characterizes the steady-state mean-square error over one sampling interval, and computes the long-run average quadratic cost. Section 4 uses numerical simulations to examine how sampling noise and control parameters affect closed-loop performance.

We use the following notation. Let $W(\cdot)$ be a standard one-dimensional Brownian motion on the complete filtered probability space $(\Omega,\mathcal{F},\mathbb{F},\mathbb{P})$. Let $\tau>0$ be the sampling interval, and let $v_k\in\mathbb R^n$ denote the measurement noise at sampling time $k\tau$ ($k=0,1,\ldots$). Let $\mathbb F=(\mathcal F_t)_{t\ge0}$ be the usual augmentation of the filtration generated jointly by $\{W(s):0\le s\le t\}$ and $\{v_k:k\tau\le t\}$, and let $\mathbb E$ denote expectation under $\mathbb P$.

For a matrix $\Lambda \in \mathbb{R}^{n\times m}$, $|\Lambda|$ denotes its spectral norm, the arithmetic square root of the largest eigenvalue of $\Lambda^\top\Lambda$.
For a square matrix $\Lambda$, $\operatorname{Tr}(\Lambda)$ denotes its trace. If $\Lambda$ is symmetric, $\lambda_{\min}(\Lambda)$ and $\lambda_{\max}(\Lambda)$ denote its smallest and largest eigenvalues, respectively.
For a positive integer $n$, let $\mathbb{S}^n$ denote the space of all symmetric $n\times n$ matrices, with $\mathbb{S}^n_{>0}$ and $\mathbb{S}^n_{\ge 0}$ denoting its positive definite and positive semidefinite subsets, respectively.
Finally, for any real number $x\in\mathbb{R}$, $\lfloor x \rfloor$ denotes the greatest integer less than or equal to $x$.

\section{Closed-loop stability of SMPC under sampling measurement noise}
This chapter investigates the effect of sampled measurement noise on closed-loop continuous-time stochastic model predictive control (SMPC) systems. The controller resets the predictor using noisy measurements at sampling instants, and the feedback control is then generated from the predicted states. For both cases of perfect model matching and small global mismatch, this chapter provides conditions for practical mean-square exponential stability of the true state. For systems whose nonlinear remainder admits a polynomial growth bound, the second moment before the state exits a prescribed neighborhood and the exit probability over a finite horizon are further estimated.
\subsection{System model and SMPC algorithm under noisy sampling}
We adopt the continuous-time SMPC framework of \cite{lu2025}. Let $W$ be a standard one-dimensional Brownian motion and let $x\in \mathbb{R}^n$ be a deterministic initial state. Consider the nonlinear controlled system
\begin{equation}
\begin{cases}\label{2.1}
\mathrm{d}Y(t)=b(Y(t),u(t))\mathrm{d}t+\sigma(Y(t),u(t))\mathrm{d}W(t),\qquad t\geq0 \\
Y(0)=x
\end{cases}
\end{equation}
where $u(t)\in\mathbb R^m$, $b,\sigma:\mathbb R^n\times\mathbb R^m\to\mathbb R^n$, and $b(0,0)=\sigma(0,0)=0$. We use the linearization of \eqref{2.1} at the origin as the prediction model,
\begin{equation}\label{2.2}
\mathrm{d}X(t)=(AX(t)+Bu(t))\mathrm{d}t+(CX(t)+Du(t))\mathrm{d}W(t)
\end{equation}
where $A,C\in\mathbb{R}^{n\times n}$ and $B,D\in\mathbb{R}^{n\times m}$. The same Brownian motion drives both models. The plant state is measured only at the sampling times $t=k\tau$, $k=0,1,\ldots$. Between sampling times the controller updates the predicted state using the Brownian increments observed so far.

Let $\tau>0$ be the sampling interval and let $Y_M$ denote the state of \eqref{2.1} under the SMPC control law. At time $k\tau$, the controller receives the measurement
\begin{equation}\label{2.3}
Z_k=Y_M(k\tau)+v_k,\qquad k=0,1,\ldots.
\end{equation}
where $v_k$ is the current measurement noise and satisfies Assumption~\ref{ass:1}. The controller takes $Z_k$ as the prediction initial value over the current sampling interval, while the actual state remains continuous at sampling instants.

Fix prediction horizon $T\geq \tau$. To obtain the feedback gain, for any $t_1\ge0$ and any $x_1\in\mathbb{R}^n$, consider
\begin{equation}\label{2.4}
\begin{cases}
\mathrm{d}X(t) = \big(AX(t)+Bu(t)\big)\mathrm{d}t + \big(CX(t)+Du(t)\big)\mathrm{d}W(t), & t\in [t_1,t_1+T],\\[4pt]
X(t_1) = x_1,
\end{cases}
\end{equation}
and minimize the following cost over $L^2_{\mathcal{F}}(t_1,t_1+T;\mathbb{R}^m)$
\begin{equation}\label{2.5}
J_T(t_1,x_1;u)=\frac12\mathbb{E}\left[\int_{t_1}^{t_1+T} \big(\langle QX(t),X(t)\rangle + \langle Ru(t),u(t)\rangle\big)\mathrm{d}t + \langle GX(t_1+T),X(t_1+T)\rangle\right]
\end{equation}
where $Q\in \mathbb{S}^n_{>0}$, $R\in \mathbb{S}^m_{>0}$, and $G\in\mathbb{S}^n_{\ge0}$. The optimal control is (see \cite{yong1999})
\[
\bar{u}_T(t;t_1,x_1)=\mathcal{K}(P_T(t-t_1))\bar{X}_T(t;t_1,x_1)
\]
Define
\begin{equation}\label{2.6}
\begin{aligned}
\mathcal{Q}(P) &:= PA + A^\top P + C^\top P C + Q, & \mathcal{S}(P) &:= B^\top P + D^\top P C, \\
\mathcal{R}(P) &:= R + D^\top P D, & \mathcal{K}(P) &:= -\mathcal{R}(P)^{-1}\mathcal{S}(P),
\end{aligned}
\end{equation}
The finite-horizon Riccati equation is
\begin{equation}\label{2.7}
\dot{P}_T(s) + \mathcal{Q}(P_T(s)) - \mathcal{S}(P_T(s))^\top\mathcal{R}(P_T(s))^{-1}\mathcal{S}(P_T(s)) = 0,\quad P_T(T)=G.
\end{equation}
Equivalently, the time-reversed Riccati solution satisfies
\begin{equation}\label{2.8}
\dot{\Sigma}(s) - \mathcal{Q}(\Sigma(s)) + \mathcal{S}(\Sigma(s))^\top\mathcal{R}(\Sigma(s))^{-1}\mathcal{S}(\Sigma(s)) = 0,\quad \Sigma(0;G)=G.
\end{equation}
Then $P_T(s)=\Sigma(T-s;G)$. Define the stored gain
\begin{equation}\label{2.9}
\Theta(s)=\mathcal{K}(\Sigma(T-s;G)),\quad 0\le s\le\tau.
\end{equation}
At time $k\tau$, the measurement system resets the predictor to $\bar{X}_T(k\tau;k\tau,Z_k)=Y_M(k\tau)+v_k$. For $t\in[k\tau,(k+1)\tau)$, apply the control input $u_M(t)=\Theta(t-k\tau)\bar{X}_T(t;k\tau,Z_k)$. Repeating this procedure yields the actual closed-loop system
\begin{equation}\label{2.10}
\begin{cases}
\mathrm{d}Y_M(t) = b(Y_M(t),\Theta(t-k\tau)\bar{X}_T(t;k\tau,Z_k))\mathrm{d}t + \sigma(Y_M(t),\Theta(t-k\tau)\bar{X}_T(t;k\tau,Z_k))\mathrm{d}W(t), & t\ge0,\\
Y_M(0)=x
\end{cases}
\end{equation}
where $\tau_t=\tau\lfloor t/\tau\rfloor$ and $\bar{X}_T(s;\tau_t,Z_k)$ is the solution of the following SDE:
\begin{equation}\label{2.11}
\begin{cases}
\mathrm{d}\bar{X}_T(s;\tau_t,Z_k) = \big(A+B\Theta(s-\tau_t)\big)\bar{X}_T(s;\tau_t,Z_k)\mathrm{d}s + \big(C+D\Theta(s-\tau_t)\big)\bar{X}_T(s;\tau_t,Z_k)\mathrm{d}W(s)\\
\bar{X}_T(\tau_t;\tau_t,Z_k)=Y_M(\tau_t)+v_k,\quad s\in[\tau_t,\tau_t+T].
\end{cases}
\end{equation}
Summarizing the above, we get the following SMPC algorithm.
\begin{algorithm}[H]
\caption{Continuous-time SMPC}
\begin{algorithmic}[1]
\Require Prediction horizon $T>0$, control horizon $0<\tau\le T$, the stored gain $\Theta$ from \eqref{2.8}-\eqref{2.9}, and causal disturbance increments.
\State Set $k\leftarrow 0$.
\While {the control task is active}
\State Obtain the noisy state measurement $Z_k$ and reset the predictor to this value.
\State For $t\in[k\tau,(k+1)\tau)$, propagate \eqref{2.11} and apply $u_M(t)=\Theta(t-k\tau)\bar{X}_T(t)$.
\State Set $k\leftarrow k+1$.
\EndWhile
\end{algorithmic}
\end{algorithm}

Let $P_\infty \in \mathbb{S}^n_{>0}$ satisfy
\begin{equation}\label{2.12}
\mathcal{Q}(P_\infty)-\mathcal{S}(P_\infty)^\top\mathcal{R}(P_\infty)^{-1}\mathcal{S}(P_\infty)=0.
\end{equation}
If $G=P_\infty$, then $\Sigma(s;G)\equiv P_\infty$, so the finite-horizon feedback gain is identically $\Theta\equiv\Theta_\infty:=\mathcal{K}(P_\infty)$ and is independent of the prediction horizon $T$. At each sampling time $k\tau$, the predictor is reset to the noisy measurement $Z_k=Y_M(k\tau)+v_k$, and the control input at that time is
$u_M(k\tau)=\Theta_\infty Z_k
=\Theta_\infty Y_M(k\tau)+\Theta_\infty v_k$. Since $Z_k$ is the initial state of \eqref{2.11}, the measurement error propagates with the predicted state over the ensuing sampling interval. Thus, even when the plant matches the prediction model exactly, measurement noise at sampling times can affect the closed-loop state through the control input.

\subsection{Basic assumptions and related definitions}
\begin{assumption}(Sampling measurement noise).\label{ass:1}
The sequence $\{v_k\}_{k\ge0}$ is an independent and identically distributed sequence of random vectors taking values in $\mathbb R^n$, and and it is independent of the Brownian motion $W(\cdot)$. For any $k\ge0$,
\begin{equation*}
\mathbb{E}[v_k]=0,\qquad
\mathbb{E}[v_kv_k^\top]=\Sigma_v,\qquad
\mathbb{E}|v_k|^2=\operatorname{tr}(\Sigma_v)\leq\sigma_v^2<\infty.
\end{equation*}
Here $\Sigma_v$ is the covariance matrix of the measurement noise at sampling times, and $\sigma_v^2$ is a uniform upper bound on its second moment. Under these conditions, $\{v_k\}$ is zero-mean discrete-time white noise.
\end{assumption}
\begin{remark}\label{re:2.1}
Given a deterministic initial state $x$, the sampled plant state $Y_M(k\tau)$ is determined by the Brownian motion up to time $k\tau$ and the previous samples of measurement noise $v_0,\dots,v_{k-1}$. Hence $v_k$ is independent of $Y_M(k\tau)$. When $Y_M(k\tau)$ is integrable, we have
$\mathbb{E}\big[Y_M(k\tau) v_k^\top\big] = 0$.
\end{remark}
\begin{definition}\label{def:2.1}
\cite{sun2020} System \eqref{2.2} is $L^2$-stabilizable if there exists a matrix $\Theta\in\mathbb{R}^{m\times n}$ such that for any $x\in\mathbb{R}^n$, the solution of
\[
\begin{cases}
\mathrm{d}X(t) = (A+B\Theta)X(t)\mathrm{d}t + (C+D\Theta)X(t)\mathrm{d}W(t), & t\ge 0,\\
X(0) = x,
\end{cases}
\]
satisfies
\[
\mathbb{E}\int_0^\infty |X(t;x)|^2 \mathrm{d}t < \infty.
\]
\end{definition}

\begin{assumption}\label{ass:2}
System \eqref{2.2} is $L^2$-stabilizable.
\end{assumption}

\begin{definition}\label{def:2.2}
The closed-loop system is globally practically mean-square exponentially stable if there exist constants $C>0$, $\lambda>0$, and $C_v\geq0$ such that, for any deterministic initial state $x\in\mathbb R^n$ and any sampled measurement noise sequence satisfying Assumption \ref{ass:1}, the corresponding closed-loop state $Y_M(t)$ satisfies
\begin{equation}\label{2.13}
\mathbb{E}|Y_M(t)|^2
\leq C e^{-\lambda t}|x|^2+C_v\sigma_v^2,
\qquad t\geq0.
\end{equation}
\end{definition}

\begin{remark}
When $\sigma_v=0$, \eqref{2.13} implies that the closed-loop system is globally mean-square exponentially stable. In the presence of sampled measurement noise, for any initial state $x\in\mathbb R^n$, the second moment of the closed-loop state satisfies
\[
\limsup_{t\to\infty}\mathbb E|Y_M(t)|^2\le C_v\sigma_v^2.
\]
\end{remark}

\subsection{Preliminary results}
\subsubsection{Algebraic Riccati quation and stabilizing feedback gain}
Define
\begin{equation}\label{2.14}
\mathcal{A}_\infty := A + B \mathcal{K}(P_\infty),\quad
\mathcal{C}_\infty := C + D \mathcal{K}(P_\infty),\quad
\Theta_\infty := -(R + D^\top P_\infty D\big)^{-1}\big(B^\top P_\infty + D^\top P_\infty C).
\end{equation}
Here $P_\infty$ is the unique positive definite solution of the ARE \eqref{2.12}. Let
\begin{equation}\label{2.15}
\mathcal{H}_\infty := Q + \Theta_\infty^\top R \Theta_\infty,\quad
K_0 := \frac{n|P_\infty|}{\lambda_{\min}(P_\infty)},\quad
\lambda_\infty := \frac{\lambda_{\min}(\mathcal{H}_\infty)}{2\lambda_{\max}(P_\infty)}.
\end{equation}
\begin{lemma}{\cite[Proposition 3.1]{sun2022}}\label{lem:2.1}
Suppose Assumption \ref{ass:2} hold, $P_\infty$ is the unique positive definite solution to the ARE \eqref{2.12}. The corresponding stabilizing feedback gain is $\Theta_\infty=\mathcal K(P_\infty)$.
Combining \eqref{2.6} and \eqref{2.14}, the ARE can be written as
\begin{equation}\label{2.16}
Q + P_\infty \mathcal{A}_\infty + \mathcal{A}_\infty^\top P_\infty + \mathcal{C}_\infty^\top P_\infty \mathcal{C}_\infty + \mathcal{K}(P_\infty)^\top R \mathcal{K}(P_\infty) = 0
\end{equation}
\end{lemma}

\subsubsection{Exponential convergence of Riccati solution and feedback gain error}
\begin{lemma}{\cite[Lemma 3.5 and 3.6]{lu2025}}\label{lem:2.2}
Suppose Assumption \ref{ass:2} hold. Let $P_\infty$ be the unique positive definite solution of the ARE \eqref{2.12}, and let $\Sigma(\cdot;G)$ be the solution of the Riccati equation \eqref{2.8}. For any $G\in \mathbb{S}^n_{\geq 0}$, there exists a constant $K_1=K_1(G)\geq 0$, depending on $G$ and the system parameters but independent of $t$, such that
\begin{equation}\label{2.17}
\big|\Sigma(t;G)-P_\infty\big| \le K_1 e^{-2\lambda_\infty t},\quad \forall t\ge 0.
\end{equation}
where $\lambda_\infty$ is given by \eqref{2.15}. When $G\geq P_\infty$, one can take
\begin{equation}\label{2.18}
K_1=\frac{n|P_\infty|}{\lambda_{\min}(P_\infty)}|G-P_\infty|.
\end{equation}
\end{lemma}

To measure the effect of the finite prediction horizon on the feedback actually applied, set
\begin{equation}\label{2.19}
\varepsilon_{T,\tau,G}:=\max_{0\le s\le\tau}\big|\Theta(s)-\Theta_\infty\big|.
\end{equation}
By the uniform bound in {\cite[Lemma 3.4]{lu2025}}, we may take
\begin{equation}\label{2.20}
M_{\mathrm{Ric}} := \max\left\{ |P_\infty|,\; K_0\left( |G| + \frac{|\mathcal{H}_\infty|}{2\lambda_\infty} \right) \right\},
\end{equation}
so that $|P_\infty|$ and $\sup_{t\ge0}|\Sigma(t;G)|$ are both bounded above by $M_{\mathrm{Ric}}$.

\begin{corollary}(Finite-horizon gain error).{\cite[Corollary 3.1]{lu2025}}\label{cor:2.1}
Under the conditions of Lemma \ref{lem:2.2}, let
\begin{equation}\label{2.21}
L_{\mathcal{K}} :=(|B|+|D||C|)\left[\lambda_{\min}(R)^{-1} +|D|^2M_{\rm Ric}\lambda_{\min}(R)^{-2}\right].
\end{equation}
Then
\begin{equation}\label{2.22}
\varepsilon_{T,\tau,G} \le L_{\mathcal{K}} K_1 e^{-2\lambda_\infty (T-\tau)}.
\end{equation}
\end{corollary}

\subsubsection{Sampling comparison lemma with constant terms and cumulative forcing terms}
\begin{lemma}(Sampling comparison with constant terms and cumulative forcing terms).\label{lem:2.3}
Let $k>0$, $\tau>0$, and $d_0\ge0$, and set
\begin{equation}\label{2.23}
L_{k,\tau}:=1+e^{k\tau/2} +\frac{2}{k}\bigl(e^{k\tau/2}-1\bigr)
+\tau e^{k\tau/2}.
\end{equation}
Let $\beta \geq 0$ satisfy
\begin{equation}\label{2.24}
\beta L_{k,\tau}\le\frac{k}{2}.
\end{equation}
Suppose that $y:[0,\infty)\to[0,\infty)$ is right-continuous and locally of bounded variation and that $m:[0,\infty)\to\mathbb{R}$ is right-continuous and nondecreasing. Let $\mathrm{d}y$ and $\mathrm{d}m$ denote their signed and positive Lebesgue--Stieltjes measures, respectively. Suppose that the following inequality holds in the sense of signed Radon measures on $(0,\infty)$,
\begin{equation}\label{2.25}
\begin{aligned}
\mathrm{d}y(t)\le\Bigg[
&-ky(t)+\beta\big(y(t)+y(\tau_t)\big)+\beta\int_{\tau_t}^{t}
\big(y(s)+y(\tau_s)\big)\,\mathrm{d}s + d_0 \Bigg]\mathrm{d}t-\mathrm{d}m(t).
\end{aligned}
\end{equation}
where $\tau_t = j\tau$ for $t\in [j\tau,\,(j+1)\tau)$ and $j=0,1,2,\dots$. Then
\begin{equation}\label{2.26}
y(t)\le y(0)e^{-kt/2}+\frac{2d_0}{k}\bigl(1-e^{-kt/2}\bigr).
\end{equation}
\end{lemma}

\noindent\textbf{Proof of Lemma \ref{lem:2.3}.}
Set $\delta:=k/2$. For any right-continuous real-valued function $f$ of locally bounded variation, define the linear operator $\mathcal B[f]$ and the comparison function $\eta$ by
\[
\mathcal B[f](t):=f(t)+f(\tau_t) +\int_{\tau_t}^{t}\big(f(s) +f(\tau_s)\big)\mathrm{d}s,\qquad
\eta(t):=y(0)e^{-\delta t} +\frac{d_0}{\delta}(1-e^{-\delta t}).
\]
Then $\eta(0)=y(0)$, $\eta'=-\delta\eta+d_0$, and $e^{\delta t}\eta(t)$ is nondecreasing. Consequently, for $0\le s\le t$ we have $\eta(s)\le e^{\delta(t-s)}\eta(t)$. Let $h=t-\tau_t\in[0,\tau)$, which gives
\begin{equation*}
\mathcal B[\eta](t)
=\eta(t)+(1+h)\eta(\tau_t)+\int_{\tau_t}^{t}\eta(s)\mathrm{d}s
\le \left[1+(1+\tau)e^{\delta\tau}+\frac{e^{\delta\tau}-1}{\delta}
\right]\eta(t)=L_{k,\tau}\eta(t).
\end{equation*}
Together with \eqref{2.24} and $\eta(t)\ge0$, this gives
\begin{equation}\label{2.27}
-k\eta(t)+\beta\mathcal B[\eta](t)+d_0 \le \big(-k+\beta L_{k,\tau}\big)\eta(t) + d_0 \le -\delta \eta(t)+d_0 =\eta'(t).
\end{equation}
Let $z(t):=y(t)-\eta(t)$, so that $z(0)=0$. By the Stieltjes product rule,
\[
\mathrm{d}\bigl(e^{kt}z(t)\bigr)
=e^{kt}\,\mathrm{d}z(t)+ke^{kt}z(t)\,\mathrm{d}t
\le\beta e^{kt}\mathcal B[z](t)\,\mathrm{d}t-e^{kt}\,\mathrm{d}m(t).
\]
Integrating over $(0,t]$ and using nonnegativity of the measure $\mathrm{d}m$ yields
\begin{equation}\label{2.28}
z(t)\leq \beta\int_0^t e^{-k(t-s)}\mathcal B[z](s)\mathrm{d}s-\int_{(0,t]}e^{-k(t-s)}\mathrm{d}m(s) \leq \beta\int_0^t e^{-k(t-s)}\mathcal B[z](s)\mathrm{d}s.
\end{equation}
Define $S_z(t):=\sup\limits_{0\le u\le t}z_+(u)$, where $z_+(u)=\max\{z(u),0\}$. It follows from the local boundedness of $z$, $S_z(t)$ nondecreasing and locally bounded, and thus locally integrable. Since
\begin{equation*}
\mathcal B[z](s)
=z(s)+z(\tau_s)+\int_{\tau_s}^{s}\bigl[z(u)+z(\tau_u)\bigr]\mathrm{d}u
\le 2(1+\tau)S_z(s).
\end{equation*}
For any $0\le u\le t$, equation~\eqref{2.28} and the estimate for $\mathcal B[z]$ give
\begin{equation*}
z_+(u) \le 2\beta(1+\tau)\int_0^u e^{-k(u-s)} S_z(s)\mathrm{d}s
\le 2\beta(1+\tau)\int_0^t S_z(s)\mathrm{d}s.
\end{equation*}
Taking the supremum over $u\in[0,t]$ gives
\[
S_z(t)\le2\beta(1+\tau)\int_0^t S_z(s)\mathrm{d}s.
\]
By Gr\"onwall's inequality, $S_z(t)=0$ for all $t\ge0$. Therefore $y(t)\le \eta(t)$. Substituting the expression for $\eta$ and using $\delta=k/2$ gives \eqref{2.26}.

\subsection{Main stability results}
\subsubsection{Exact linear system}
For a fixed triple $(T,\tau,G)$, let
\begin{equation}\label{2.29}
\mathcal{M}(s):=P_\infty\big(A+B\Theta(s)\big)+\big(A+B\Theta(s)\big)^\top P_\infty+\big(C+D\Theta(s)\big)^\top P_\infty\big(C+D\Theta(s)\big),
\end{equation}
and define
\begin{equation}\label{2.30}
\alpha_{T,\tau,G}:=-\max_{0\le s\le\tau}\lambda_{\max}\big(P_\infty^{-1/2}\mathcal{M}(s)P_\infty^{-1/2}\big).
\end{equation}
Then $\alpha_{T,\tau,G}>0$ means that $V(x)=x^\top P_\infty x$ is a common quadratic Lyapunov function for all gains over the control implementation interval, with a uniform mean-square decay margin $\alpha_{T,\tau,G}$.
\begin{proposition}(Computable lower bound, see {\cite[proposition 2.1]{lu2025}}). Define
\begin{equation}\label{2.31}
\alpha_\infty:=\lambda_{\min}\big(P_\infty^{-1/2}\mathcal{H}_\infty P_\infty^{-1/2}\big).
\end{equation}
Then
\begin{equation}\label{2.32}
\alpha_{T,\tau,G}\geq \alpha_\infty-\frac{2\big(|P_\infty B|+|\mathcal{C}_\infty^\top P_\infty D|\big)\varepsilon_{T,\tau,G}+|D^\top P_\infty D|\varepsilon_{T,\tau,G}^2}{\lambda_{\min}(P_\infty)}.
\end{equation}
In particular, when $G=P_\infty$, we have $\varepsilon_{T,\tau,G}=0$, and for any $T\ge\tau>0$ we have $\alpha_{T,\tau,G}=\alpha_\infty$.
\end{proposition}

For a fixed candidate $(T,\tau,G)$, let $M_\Theta := \displaystyle\max_{0\leq s\leq \tau} |\Theta(s)|,\ p := |P_\infty|,\ m := \lambda_{\min}(P_\infty),\ \alpha := \alpha_{T,\tau,G}$ and define the following explicit constants:
\begin{equation}
\begin{aligned}\label{2.33}
&c_\Theta := 2(1+M_\Theta),\ b_\Theta := |B|M_\Theta,\ d_\Theta := |D|M_\Theta,\ c_C := |C| + |D|M_\Theta,\ c_Q :=2p(b_\Theta + c_C d_\Theta) \\
&c_0 := 2|A| + 1 + 2|C|^2,\ c_f := 6c_\Theta^2,\ a_\varepsilon := 2p\big[b_\Theta + c_C d_\Theta + c_\Theta(1 + c_C + d_\theta)\big],\ c_e:=\frac{c_Q^2}{2\alpha m}+p d_\Theta^2 \\
&c_1:=2|A| + |C|^2,\ c_\varepsilon := \frac{a_\varepsilon^2}{\alpha m} + p\big[(d_\Theta+c_\Theta)^2+c_\Theta^2\big],\ c_Y :=\frac{2p c_\Theta (1+c_C) + 2p c_\Theta^2 }{m}.
\end{aligned}
\end{equation}

\begin{theorem}(Exact linear system).\label{thm:2.1}
Suppose that Assumptions \ref{ass:1}--\ref{ass:2} hold and the actual system \eqref{2.1} coincides with the prediction model \eqref{2.2}. If $\alpha>0$, we have
\begin{equation}\label{2.34}
\mathbb{E}|Y_M(t)|^2 \leq
\frac{\langle P_\infty x, x \rangle}{\lambda_{\min}(P_\infty)} e^{-\frac{\alpha}{2} t}
+ \frac{2c_e e^{c_1 \tau}}{\alpha m} \sigma_v^2, \quad t\geq 0.
\end{equation}
\end{theorem}
\noindent\textbf{Proof of Theorem \ref{thm:2.1}.}
For $t \in [k\tau, (k+1)\tau)$, write
\[
X_t := \bar{X}_T\big(t; k\tau, Z_k\big),\quad \Theta_t := \Theta(t - k\tau),\quad \varepsilon(t) := X_t - Y_M(t).
\]
Substituting $X_t=Y_M(t)+\varepsilon(t)$ into system~\eqref{2.10} gives
\begin{equation}\label{2.35}
\begin{aligned}
\mathrm{d}Y_M(t) = \big[A_t Y_M(t) + B\Theta_t\varepsilon(t)\big]\mathrm{d}t + \big[C_t Y_M(t) + D\Theta_t\varepsilon(t)\big]\mathrm{d}W(t).
\end{aligned}
\end{equation}
where $A_t = A + B\Theta_t$ and $C_t = C + D\Theta_t$, and $\varepsilon(t)=X_t-Y_M(t)$ satisfies
\begin{equation}\label{2.36}
\mathrm{d}\varepsilon(t)=A\varepsilon(t)\mathrm{d}t+C\varepsilon(t)\mathrm{d}W(t), \qquad
\varepsilon(k\tau)=v_k
\end{equation}
Apply It\^o's formula to $|\varepsilon(t)|^2$ and take expectations. Gr\"onwall's inequality on the current sampling interval gives
\begin{equation}\label{2.37}
\mathbb{E}|\varepsilon(t)|^2 \le e^{c_1(t-\tau_t)} \sigma_v^2
\leq e^{c_1\tau} \sigma_v^2
\end{equation}
Take $V(y)=\langle P_\infty y,y\rangle$, apply It\^o's formula to $V(Y_M(t))$, and take expectations. Using $Y_M(t)^\top \mathcal{M}(t \bmod \tau) Y_M(t) \leq -\alpha V(Y_M(t))$ gives
\begin{equation*}
\frac{\mathrm{d}}{\mathrm{d}t} \mathbb{E} V(Y_M(t))
\leq \mathbb{E}\big[ -\alpha V(Y_M(t)) + c_Q |Y_M(t)| |\varepsilon(t)| + p d_\Theta^2|\varepsilon(t)|^2\big]
\end{equation*}
By Young's inequality,
\[
c_Q |Y_M(t)| |\varepsilon(t)|
\leq \frac{\alpha m}{2}|Y_M(t)|^2 + \frac{c_Q^2}{2\alpha m} |\varepsilon(t)|^2
\leq \frac{\alpha}{2} V(Y_M(t)) + \frac{c_Q^2}{2\alpha m} |\varepsilon(t)|^2
\]
we obtain
\begin{equation}\label{2.38}
\frac{\mathrm{d}}{\mathrm{d}t}\mathbb{E}V(Y_M(t)) \leq -\frac{\alpha}{2} \mathbb{E}V(Y_M(t)) + c_e \mathbb{E}|\varepsilon(t)|^2.
\end{equation}
Substitute \eqref{2.37} into \eqref{2.38}, multiply both sides by the integrating factor $e^{\frac{\alpha}{2} t}$, and integrate over $[0,t]$ to obtain
\begin{equation*}
\mathbb{E}V(Y_M(t)) \leq V(x) e^{-\frac{\alpha}{2} t} + \frac{2c_e e^{c_1 \tau} \sigma_v^2}{\alpha}(1-e^{-\frac{\alpha}{2} t})
\end{equation*}
Combining $\mathbb{E}|Y_M(t)|^2\leq \frac{1}{m}\mathbb{E}V(Y_M(t))$ and $1-e^{-\frac{\alpha}{2} t}\leq1$ yields \eqref{2.34}.

\subsubsection{Globally small linear-growth mismatch}
Suppose there exists $0\leq L\leq1$ such that for all $(Y,u),(Y',u')\in\mathbb{R}^n\times\mathbb{R}^m$,
\begin{equation}\label{2.39}
|b(Y,u)-b(Y',u') - A(Y-Y') - B(u-u')| \le L\big(|Y-Y'| + |u-u'|\big),
\end{equation}
\begin{equation}\label{2.40}
|\sigma(Y,u)-\sigma(Y',u') - C(Y-Y') - D(u-u')| \le L\big(|Y-Y'| + |u-u'|\big).
\end{equation}

\begin{theorem}(Linear-growth case)\label{thm:2.2}
Suppose Assumptions \ref{ass:1}--\ref{ass:2} and conditions \eqref{2.39}--\eqref{2.40} hold. Let $\alpha>0$, using the explicit constants in \eqref{2.33}, if $\mu_{L,T,\tau}<0$, then there exists a constant $\lambda>0$ such that
\begin{equation}\label{2.41}
\mathbb{E}|Y_M(t)|^2 \leq \frac{\langle P_\infty x, x\rangle}{\lambda_{\min}(P_\infty)} e^{-\lambda t}+ \frac{c_\varepsilon e^{(c_0 + c_f L^2)\tau}}{-\mu_{L,T,\tau} m} \sigma_v^2,\quad t\ge 0.
\end{equation}
where
\begin{equation}\label{2.42}
\mu_{L,T,\tau} := -\frac{\alpha}{2} + c_Y L + \frac{c_\varepsilon c_f}{m} L^2 \tau e^{(c_0 + c_f L^2)\tau}
\end{equation}
Therefore, the closed-loop system is globally practically mean-square exponentially stable.
\end{theorem}

\noindent\textbf{Proof of Theorem \ref{thm:2.2}.}
For $t \in [k\tau, (k+1)\tau)$, write
\[
X_t := \bar{X}_T\big(t; k\tau, Z_k\big),\quad \Theta_t := \Theta(t - k\tau),\quad \varepsilon(t) := X_t - Y_M(t).
\]
Let
\[
R_b(t) := b\big(Y_M(t), \Theta_t X_t\big) - A Y_M(t) - B \Theta_t X_t,\quad
R_\sigma(t) := \sigma\big(Y_M(t), \Theta_t X_t\big) - C Y_M(t) - D \Theta_t X_t
\]
Since $X_t = Y_M(t) + \varepsilon(t)$, conditions \eqref{2.39}--\eqref{2.40} give
\begin{equation}\label{2.43}
|R_b(t)|+|R_\sigma(t)|
\leq c_\Theta L \big(|Y_M(t)|+|\varepsilon(t)|\bigr)
\end{equation}
Subtracting the plant equation from the predictor equation yields
\begin{equation}\label{2.44}
\mathrm{d}\varepsilon(t)=\big(A\varepsilon(t)-R_b(t)\big)\mathrm{d}t+\big(C\varepsilon(t)-R_\sigma(t)\big) \mathrm{d}W(t), \qquad
\varepsilon(k\tau^+)=v_k
\end{equation}
Applying It\^o's formula to $|\varepsilon(t)|^2$ and using Young's inequality $2ab \leq a^2 + b^2$ gives
\begin{equation*}
\frac{\mathrm{d}}{\mathrm{d}t}\mathbb{E}|\varepsilon(t)|^2 \leq c_0\mathbb{E}|\varepsilon(t)|^2 + \mathbb{E}|R_b(t)|^2 + 2\mathbb{E}|R_\sigma(t)|^2 \leq (c_0 + c_f L^2)\mathbb{E}|\varepsilon(t)|^2 + c_f L^2 \mathbb{E}|Y_M(t)|^2
\end{equation*}
Gr\"onwall's inequality on the current sampling interval gives
\begin{equation}\label{2.45}
\mathbb{E}|\varepsilon(t)|^2 \leq e^{(c_0 + c_f L^2)\tau}\sigma_v^2 + c_f L^2 e^{(c_0 + c_f L^2)\tau} \int_{\tau_t}^{t} \mathbb{E}|Y_M(s)|^2 \mathrm{d}s.
\end{equation}
The plant state equation can be written as
\[
\begin{aligned}
\mathrm{d}Y_M(t)=[A_t Y_M(t)+B\Theta_t\varepsilon(t)+R_b(t)]\mathrm{d}t +[C_t Y_M(t)+D\Theta_t\varepsilon(t)+R_\sigma(t)]\mathrm{d}W.
\end{aligned}
\]
For $V(y) = \langle P_\infty y, y\rangle$, the definition of $\alpha = \alpha_{T,\tau,G}$ gives $\langle \mathcal{M}(t \bmod \tau) y, y\rangle \le -\alpha V(y)$. Apply It\^o's formula to $V(Y_M(t))$, expand the remainder terms, and use \eqref{2.43}, $L^2 \le L$, and Young's inequality to obtain
\begin{equation}\label{2.46}
\begin{aligned}
\frac{\mathrm{d}}{\mathrm{d}t} \mathbb{E} V(Y_M(t))
\leq (-\frac{\alpha}{2} + c_Y L)\mathbb{E}V(Y_M(t))
+ c_\varepsilon\mathbb{E}|\varepsilon(t)|^2
\end{aligned}
\end{equation}
Substitute \eqref{2.45} into \eqref{2.46}, since $\mu_{L,T,\tau}<0$, by continuity we can choose a sufficiently small $\lambda>0$ such that
\[
-\frac{\alpha}{2} + c_Y L + \lambda + \frac{c_\varepsilon c_f}{m} L^2 \tau e^{(c_0 + c_f L^2 + \lambda)\tau} < 0.
\]
Take the comparison function
\[
\overline{V}(t) = V(x)e^{-\lambda t} + \frac{c_\varepsilon e^{(c_0 + c_f L^2)\tau}}{-\mu_{L,T,\tau}} \sigma_v^2.
\]
Using $\mathbb{E}|Y_M(t)|^2 \le m^{-1}\mathbb{E}V(Y_M(t))$ and $0\le t-\tau_t \le \tau$, one can readily verify that $\overline{V}(t)$ is an upper solution to the corresponding integro-differential inequality. Moreover, since $\mathbb{E}V(Y_M(0)) = V(x) \le \overline{V}(0)$, it follows from the comparison principle that
\[
\mathbb{E}|Y_M(t)|^2 \le \frac{\langle P_\infty x,x\rangle}{\lambda_{\min}(P_\infty)} e^{-\lambda t} + \frac{c_\varepsilon e^{(c_0 + c_f L^2)\tau}}{-\mu_{L,T,\tau} m}\sigma_v^2,\quad t\ge 0.
\]

\subsubsection{Polynomial-growth case}
\begin{assumption}\label{ass:3}
For some integer $q\ge 2$, the functions $b$ and $\sigma$ are q-times continuously differentiable, with all q-th order derivatives bounded.
\end{assumption}

Take $A,B,C,D$ to be the first derivatives of the functions at $(0,0)$. Taylor’s formula gives a constant $C_q>0$ such that
\begin{equation}\label{2.47}
|b(Y,u)-AY-Bu|+|\sigma(Y,u)-CY-Du|
\le C_q \sum_{i=2}^{q}\big(|Y|+|u|\big)^i.
\end{equation}
Fix design parameters satisfying $\alpha:=\alpha_{T,\tau,G}>0$ and write
$k_0:=\alpha/2,\ p:=|P_\infty|,\ m:=\lambda_{\min}(P_\infty),\ M_\Theta:=\max_{0\le s\le\tau}|\Theta(s)|$.
Write $\mu_2(M):=\lambda_{\max}\big((M+M^\top)/2\big)$ and define
\begin{equation}\label{2.48}
\begin{aligned}
&\kappa_q^+ := \max\left\{0,\max_{2\le i\le q}\max_{0\le s\le\tau} i\left[2\mu_2\big(A+B\Theta(s)\big)+(2i-1)\big|C+D\Theta(s)\big|^2\right]\right\},\ d_\Theta:=|D|M_\Theta,\\
&c_0 := 2|A|+1+2|C|^2, \ c_C:=|C|+|D|M_\Theta,\
b_\Theta := |B|M_\Theta, \ c_{\mathrm{rem}} := C_q^2(q-1)2^{2q-1}\max\big\{1,M_\Theta^{2q}\big\} ,\\
&a_E := 2p\big(b_\Theta + c_C d_\Theta\big), \ a_R:=2p(1+c_C),\
c_E := \frac{a_E^2}{\alpha m}+2pd_\Theta^2, \ c_R:=\frac{2a_R^2}{\alpha m}+2p, \ d_v: =c_E e^{c_0\tau}\sigma_v^2,\\
&\gamma_\tau := \max\big\{c_R,\ 2c_E e^{c_0\tau},\ c_R+2c_E\tau e^{c_0\tau}\big\},\
\Gamma_{\mathrm{nl}}(\tau) := \frac{2^{2q-1} c_{\mathrm{rem}} e^{\kappa_q^+ \tau}}{m}\gamma_\tau,\ D_v :=d_v + \big(c_R + 2c_E \tau e^{c_0 \tau}\big) h_v.
\end{aligned}
\end{equation}
For $r\in(0,1]$, set
\begin{equation}\label{2.49}
\rho_{r,\tau} := \frac{2^{2q-1} c_{\mathrm{rem}} e^{\kappa_q^+ \tau}}{m}\sum_{j=1}^{q-1} r^{2j},\quad
\beta_{r,\tau} := \rho_{r,\tau}\gamma_\tau
=\Gamma_{\mathrm{nl}}(\tau)\sum_{j=1}^{q-1} r^{2j},
\end{equation}
and define
\begin{equation}\label{2.50}
L_{k_0,\tau}:=1+e^{k_0\tau/2}+\frac{2}{k_0}\big(e^{k_0\tau/2}-1\big)+\tau e^{k_0\tau/2}.
\end{equation}

\begin{theorem}(Finite-horizon high-probability local stability)\label{thm:2.3}
Suppose Assumptions \ref{ass:1}--\ref{ass:3} hold and $\mathbb{E}|v_k|^{2q} < \infty$. Let $\alpha_{T,\tau,G}>0$ and choose $r\in(0,1]$ such that
\begin{equation}\label{2.51}
\beta_{r,\tau} L_{k_0,\tau} \le \frac{k_0}{2}.
\end{equation}
Let $\vartheta$ be the lifetime of the maximal local strong solution of $Y_M(\cdot)$, and let
\begin{equation}\label{2.52}
\zeta_r:=\inf\bigl\{t\in[0,\vartheta): |Y_M(t)|\ge r\bigr\},\quad \inf \varnothing = \infty.
\end{equation}
Then
\begin{equation}\label{2.53}
\mathbb{E}\bigl[\mathbf{1}_{\{t<\zeta_r\}}|Y_M(t)|^2\bigr]
\le \frac{\lambda_{\max}(P_\infty)}{\lambda_{\min}(P_\infty)}|x|^2 e^{-k_0 t/2} + \frac{2D_v}{m k_0}, \quad t\ge0
\end{equation}
Moreover, for any finite horizon $\mathcal H>0$,
\begin{equation}\label{2.54}
\mathbb P(\zeta_r\le \mathcal{H})\le \frac{3\lambda_{\max}(P_\infty)}{m r^2}|x|^2 +\frac{D_v}{m r^2} \big(1 + \frac{4\beta_{r,\tau}}{k_0}\big) \mathcal{H}.
\end{equation}
Set $\Delta_\mathcal{H}=\left(1+\frac{4\beta_{r,\tau}}{k_0}\right)D_v\mathcal{H}$ and choose any $\eta\in(0,1)$. For each finite horizon $\mathcal{H}>0$ satisfying $\Delta_\mathcal{H}<\eta mr^2$, if the initial value $x$ satisfies
\begin{equation}\label{2.55}
|x| \leq x_{\mathrm{cert}}(\eta,r,\mathcal{H}):=r\min\left\{\frac12,\left(\frac{\eta m}{3\lambda_{\max}(P_\infty)}-\frac{\Delta_\mathcal{H}}{3\lambda_{\max}(P_\infty)r^2}\right)^{1/2}\right\},
\end{equation}
then
\begin{equation}\label{2.56}
\mathbb{P}\big(\vartheta>\mathcal{H},|Y_M(t)|<r,\ \forall t\in[0,\mathcal{H}]\big)\ge 1-\eta.
\end{equation}
\end{theorem}

\noindent\textbf{Proof of Theorem \ref{thm:2.3}.}
Within each sampling interval $[\ell\tau,(\ell+1)\tau)$, write
\[
X_t:= \bar{X}_T(t;\tau_t,Z_k),\quad
\Theta_t:=\Theta(t\bmod\tau),\quad
\varepsilon(t):= X_t-Y_M(t).
\]
Assumption~\ref{ass:3} gives local Lipschitz continuity. Solving recursively over the sampling intervals therefore gives a unique maximal local strong solution to the coupled plant and predictor equations, with lifetime $\vartheta$. The proof uses the explicitly computable constants in \eqref{2.48}.

\textit{Step 1. localization and finite-horizon non-explosion.}
Fix any $\mathcal{H}>0$ and choose a radius satisfying \eqref{2.51}, denoted by $r$. On the event $\{\zeta_r>\mathcal{H},\,\vartheta \leq \mathcal{H}\}$, the definition of $\zeta_r$ implies that for $t<\vartheta$ we have $|Y_M(t)|<r$, so the plant state remains bounded. The predictor satisfies a linear stochastic differential equation with bounded coefficients and cannot explode on a finite sampling interval. A finite lifetime $\vartheta$ contains only finitely many sampling intervals, so the predictor and the joint state are almost surely bounded on $[0,\vartheta)$. By maximality, a finite time cannot be an explosion time if the solution remains bounded up to that time. Thus
\begin{equation}\label{2.57}
\mathbb{P}\big(\zeta_r>\mathcal{H},\,\vartheta \leq \mathcal{H}\big)=0,
\quad \text{equivalently}\quad
\{\zeta_r>\mathcal{H}\}\subseteq\{\vartheta>\mathcal{H}\}\quad \text{a.s.}
\end{equation}
If $\zeta_r \leq \mathcal{H}$, then $\zeta_r<\vartheta$ by definition. If $\zeta_r>\mathcal{H}$, the preceding result gives $\vartheta>\mathcal{H}$ almost surely. Thus, for all times satisfying $t\in[0,\mathcal{H}]$ and $t<\zeta_r$, the processes $Y_M(t)$, $X_t$, and $\varepsilon(t)$ are well defined almost surely. In addition, the stopped state $Y_M(t\wedge\zeta_r)$ is well defined almost surely on the entire interval $[0,\mathcal{H}]$.

Set $\chi_t:=\mathbf 1_{\{t<\zeta_r\}}$. Multiplying an expression by $\chi_t$ means that it takes its pre-exit value when $t<\zeta_r$ and, when $t\ge\zeta_r$, is assigned the value $0$. Thus for $t\geq\zeta_r$ the killed expressions vanish, whereas $Y_M(t\wedge\zeta_r)=Y_M(\zeta_r)$. The stopped process retains its exit value without specifying any dynamics after exit.

Take the Lyapunov function $V(y)=\langle P_\infty y,y\rangle$. Since $m=\lambda_{\min}(P_\infty)$, we have
\begin{equation}\label{2.58}
m|y|^2 \le V(y)\le \lambda_{\max}(P_\infty)|y|^2.
\end{equation}
Define the killed Lyapunov moment
\[
\Xi(t):=\mathbb{E}\big[\chi_t V(Y_M(t))\big].
\]
and the nonlinear remainder terms
\begin{align*}
R_b(t):=b\bigl(Y_M(t),\Theta_t X_t\bigr)-A Y_M(t)-B\Theta_t X_t,\quad
R_\sigma(t):=\sigma\bigl(Y_M(t),\Theta_t X_t\bigr)-C Y_M(t)-D\Theta_t X_t.
\end{align*}

\textit{Step 2. eliminated predictor moment estimates and nonlinear remainder bounds.}
Although $|Y_M(t)|<r$ before exit, this does not give a deterministic bound on $X_t$. To estimate the predictor moments, on the interval $t\in[\ell\tau,(\ell+1)\tau)$ define the killed predictor $\hat X_t$ by
\[
\begin{cases}
\mathrm{d}\hat X_t =\bigl(A+B\Theta(t-\ell\tau)\bigr)\hat X_t \mathrm{d}t
+\bigl(C+D\Theta(t-\ell\tau)\bigr)\hat X_t \mathrm{d}W(t),\\
\hat X_{\ell\tau}= \chi_{\ell\tau}(Y_M(\ell\tau)+v_\ell).
\end{cases}
\]
On the event $\{t<\zeta_r\}$, pathwise uniqueness gives $\hat X_t=X_t$. For $i=2,\dots,q$, applying It\^o's formula to $|\hat X_t|^{2i}$ gives a drift term bounded above by $\kappa_q^+|\hat X_t|^{2i}$, where $\kappa_q^+$ is given by \eqref{2.48}. Standard conditional moment estimates for linear SDEs then yield
\begin{equation}\label{2.59}
\mathbb{E}\big[|\hat X_t|^{2i}\,\big|\,\mathcal{F}_{\tau_t}\big]
\le e^{\kappa_q^+\tau}\,\chi_{\tau_t}\big|Y_M(\tau_t)+v_k\big|^{2i}.
\end{equation}
On $\{t < \zeta_r\}$, applying \eqref{2.47} and the inequalities $\left(\sum_{i=2}^{q} a_i\right)^2 \le (q-1)\sum_{i=2}^{q} a_i^2$ and $(a+b)^{2i}\le 2^{2i-1}(a^{2i}+b^{2i})$ gives the following estimate for the squared remainders.
\[
|R_b(t)|^2+|R_\sigma(t)|^2
\le c_{\mathrm{rem}}\sum_{i=2}^q\bigl(|Y_M(t)|^{2i}+|X_t|^{2i}\bigr).
\]
Write $\mathfrak R(t):=\mathbb{E}\big[\chi_t\big(|R_b(t)|^2+|R_\sigma(t)|^2\big)\big]$. Before exit, $|Y_M(t)|<r$, so for $i=2,\dots,q$, we obtain from \eqref{2.58}
\[
\mathbb{E}\big[\chi_t|Y_M(t)|^{2i}\big]
\le r^{2i-2}\mathbb{E}\big[\chi_t|Y_M(t)|^2\big]
\le \frac{r^{2i-2}}{m}\Xi(t).
\]
Write $\nu_{2i}:=\mathbb E|v_k|^{2i}$. For the predictor term, on $\{t<\zeta_r\}$ we have $X_t=\widehat{X}_t$. The tower property and \eqref{2.59} therefore give
\[
\mathbb E[\chi_t|X_t|^{2i}]
=\mathbb E[\chi_t|\widehat X_t|^{2i}]
\le \mathbb E|\widehat X_t|^{2i}
=\mathbb E \bigg[\mathbb E \big[|\widehat X_t|^{2i}\mid\mathcal F_{\tau_t}\big]\bigg]
\le 2^{2i-1} e^{\kappa_q^+\tau} \big[\frac{r^{2i-2}}{m}\,\Xi(\tau_t)+\nu_{2i}\big].
\]
Combining these estimates using $e^{\kappa_q^+\tau} \geq 1$ and $2^{2i-1}\le2^{2q-1}$ gives the following upper bound on the expected squared remainders.
\[
\mathfrak{R}(t) \leq \frac{2^{2q-1} c_{\mathrm{rem}} e^{\kappa_q^+ \tau}}{m} \sum_{i=2}^{q} r^{2i-2} \big(\Xi(t) + \Xi(\tau_t)\big) +  c_{\mathrm{rem}} e^{\kappa_q^+ \tau} \sum_{i=2}^{q} 2^{2i-1} \nu_{2i}
\]
Thus
\begin{equation}\label{2.60}
\mathfrak R(t)
\le \rho_{r,\tau}\big(\Xi(t)+\Xi(\tau_t)\big) + h_v.
\end{equation}
where
\[
\rho_{r,\tau}:=\frac{2^{2q-1} c_{\mathrm{rem}}e^{\kappa_q^+\tau}}{m}\sum_{j=1}^{q-1}r^{2j} , \qquad
h_v:=c_{\rm rem}e^{\kappa_q^+\tau} \sum_{i=2}^{q} 2^{2i-1}\nu_{2i}.
\]

\textit{Step 3. pre-exit prediction error estimates.}
Before exit, subtracting the plant equation from the predictor equation shows that the prediction error $\varepsilon(t)$ satisfies
\begin{equation}\label{2.61}
\mathrm{d}\varepsilon(t)=\bigl(A\varepsilon (t)-R_b (t)\bigr)\mathrm{d}t+\bigl(C\varepsilon(t)-R_\sigma(t)\bigr)\mathrm{d}W(t),
\qquad \varepsilon(\tau_t)=v_k.
\end{equation}
Fix any deterministic time $\theta$ and set $a=\tau_\theta$. On $[\tau_\theta,\theta]$, construct the auxiliary process $\overline{\varepsilon}(t)$ satisfying
\[
\begin{cases}
\mathrm{d}\overline{\varepsilon}(t)=\bigl(A\overline{\varepsilon}(t)-\chi_t R_b(t)\bigr)\mathrm{d}t +\bigl(C\overline{\varepsilon}(t)-\chi_t R_\sigma(t)\bigr)\mathrm{d}W(t),\\
\overline{\varepsilon}(a)=v_k.
\end{cases}
\]
On the event $\{\theta<\zeta_r\}$, pathwise uniqueness gives $\chi_\theta|\varepsilon(\theta)|^2=\chi_\theta|\overline{\varepsilon}(\theta)|^2\le |\overline{\varepsilon}(\theta)|^2$. Applying It\^o's formula to $|\overline{\varepsilon}(t)|^2$ gives
\[
\frac{\mathrm{d}}{\mathrm{d}t}\mathbb{E}|\overline{\varepsilon}(t)|^2
\le c_0\mathbb{E}|\overline{\varepsilon}(t)|^2
+2\mathbb{E}\big[\chi_t\big(|R_b(t)|^2+|R_\sigma(t)|^2\big)\big]
=c_0\mathbb{E}|\overline{\varepsilon}(t)|^2+2\mathfrak R(t).
\]
Let $\mathfrak E(t):=\mathbb{E}\big[\chi_t|\varepsilon(t)|^2\big]$ denote the killed second moment of the prediction error. By Gr\"onwall's inequality,
\begin{equation}\label{2.62}
\mathfrak E(t) \le e^{c_0\tau}\sigma_v^2 + 2e^{c_0\tau}\int_{\tau_t}^t \mathfrak R(s)\mathrm{d}s.
\end{equation}
Integrating over time and using the fact that each value of the inner integration variable is counted over an outer interval of length at most $\tau$ gives
\begin{equation}\label{2.63}
\int_0^t \mathfrak E(s)\mathrm{d}s \le \int_0^t e^{c_0\tau}\sigma_v^2 \mathrm{d}s + 2\tau e^{c_0\tau}\int_0^t \mathfrak R(s)\mathrm{d}s.
\end{equation}

\textit{Step 4. stopped–killed decomposition.}
It suffices to consider $|x|<r$. If $|x|\ge r$, then $\zeta_r=0$ and \eqref{2.53} follows directly.
Define
\[
\Psi(t):=\mathbb{E}V\big(Y_M(t\wedge\zeta_r)\big),\qquad
B_r(t):=\mathbb{E}\Big[\mathbf 1_{\{\zeta_r\le t\}}V\big(Y_M(\zeta_r)\big)\Big].
\]
The pathwise identity
\[
\chi_t V(Y_M(t))
=V(Y_M(t\wedge\zeta_r))
-\mathbf 1_{\{\zeta_r\le t\}}V(Y_M(\zeta_r))
\]
gives $\Xi(t)=\Psi(t)-B_r(t)$. For $t<\zeta_r$, write
\begin{align*}
b_t = A_t Y_M(t)+B\Theta_t\varepsilon(t)+R_b(t),\quad
\sigma_t = C_t Y_M(t)+D\Theta_t\varepsilon(t)+R_\sigma(t),
\end{align*}
Then
\[
\mathrm{d}Y_M(t\wedge\zeta_r)=\chi_t b_t\,\mathrm{d}t+\chi_t\sigma_t\,\mathrm{d}W(t).
\]
Define the generator density
\[
g(t):=\mathbb{E}\Big[\chi_t\Big(2\langle P_\infty Y_M(t),b_t\rangle
+\langle P_\infty \sigma_t,\sigma_t\rangle\Big)\Big].
\]
Applying It\^o's formula to $V(Y_M(t\wedge\zeta_r))$ and taking expectations gives
\[
\Psi(t)=V(x)+\int_0^t g(s)\mathrm{d}s.
\]
Since $|x|<r$ and the paths are continuous, $\zeta_r>0$ holds almost surely. Combining $\Xi=\Psi-B_r$ with $\Xi(0)=V(x),\,B_r(0)=0$ gives
\begin{equation}\label{2.64}
\Xi(t)=\Xi(0)+\int_0^t g(s)\mathrm{d}s - B_r(t).
\end{equation}
Since $B_r$ is right-continuous and nondecreasing and $t\mapsto\int_0^t g(s)\mathrm{d}s$ is locally absolutely continuous, equation~\eqref{2.64} shows that $\Xi$ is right-continuous and belongs to $BV_{\mathrm{loc}}([0,\infty))$. Thus,
taking the Lebesgue--Stieltjes differential in \eqref{2.64} gives the following identity of signed Radon measures on $(0,\infty)$.
\begin{equation}\label{2.65}
\mathrm{d}\Xi(t)=g(t)\mathrm{d}t - \mathrm{d}B_r(t).
\end{equation}
Hence $\Xi(t)$ and $B_r(t)$ satisfy all the regularity assumptions of Lemma \ref{lem:2.3}.

\textit{Step 5. generator estimates and sampling comparison.}
On $\{t<\zeta_r\}$, expand the inner products in the generator to obtain
\begin{align*}
&2\langle P_\infty Y_M(t),b_t\rangle+\langle P_\infty\sigma_t,\sigma_t\rangle\\
\le{}& -\alpha V(Y_M(t))
+a_E|Y_M(t)||\varepsilon(t)|
+a_R|Y_M(t)|\big(|R_b(t)|+|R_\sigma(t)|\big)
+2pd_\Theta^2|\varepsilon(t)|^2
+2p\big|R_\sigma(t)\big|^2.
\end{align*}
Use Young's inequality $ab\le \dfrac{\alpha m}{4}a^2+\dfrac{1}{\alpha m}b^2$ to absorb the cross terms into the negative Lyapunov drift. Together with $m|y|^2 \leq V(y)$, this gives
\[
a_E|Y_M||\varepsilon| \leq \frac{\alpha m}{4}|Y_m|^2++\frac{a_E^2}{\alpha m}|\varepsilon|^2 \le \frac{\alpha}{4}V(Y_M)+\frac{a_E^2}{\alpha m}|\varepsilon|^2,
\]
\[
a_R|Y_M|\big(|R_b|+|R_\sigma|\big)
\le \frac{\alpha m}{4}|Y_M|^2+\frac{a_R^2}{\alpha m}(|R_b|+|R_\sigma|)^2 \leq \frac{\alpha}{4}V(Y_M)+\frac{2a_R^2}{\alpha m}\big(|R_b|^2+|R_\sigma|^2\big).
\]
Thus the cross terms offset at most $\dfrac{\alpha}{2}V(Y_M(t))$ of the negative drift. Multiply both sides by $\chi_t$ and take expectations. Writing $k_0=\alpha/2$ and using the definitions of $c_E$ and $c_R$ gives
\begin{equation}\label{2.66}
g(t)\le -k_0\Xi(t)+c_E\mathfrak E(t)+c_R\mathfrak R(t).
\end{equation}
By \eqref{2.60} and \eqref{2.62},
\[
\begin{cases}
c_R \mathfrak{R}(t) \le c_R \rho_{r,\tau} \big(\Xi(t) + \Xi(\tau_t)\big)+c_R h_v,\\
c_E \mathfrak{E}(t) \le c_E e^{c_0\tau}\sigma_v^2+2 c_E e^{c_0 \tau} \int_{\tau_t}^{t} \big[\rho_{r,\tau}\big(\Xi(s) + \Xi(\tau_s)\big) + h_v \big] \mathrm{d}s.
\end{cases}
\]
By \eqref{2.48}--\eqref{2.49} and the definitions there of $\gamma_\tau$, $\Gamma_{\mathrm{nl}}(\tau)$, and $\beta_{r,\tau}$, both coefficients on the right-hand side are bounded above by $\beta_{r,\tau}$. Combining these estimates with \eqref{2.65} gives
\[
\mathrm{d}\Xi(t) \le \Big[-k_0\Xi(t)+\beta_{r,\tau}\big(\Xi(t)+\Xi(\tau_t)\big)+ D_v +\beta_{r,\tau}\int_{\tau_t}^t\big(\Xi(s)+\Xi(\tau_s)\big)\mathrm{d}s\Big]\mathrm{d}t
-\mathrm{d}B_r(t).
\]
Lemma \ref{lem:2.3} and condition \eqref{2.51} imply
\begin{equation}\label{2.67}
\Xi(t)\leq \Xi(0)e^{-\frac{k_0}{2} t}+\frac{2D_v}{k_0}(1-e^{-\frac{k_0}{2} t}),\quad t\ge0.
\end{equation}
Combining \eqref{2.58} with $1-e^{-\frac{k_0}{2} t}\leq 1$ proves \eqref{2.53}.

\textit{Step 6. stopping-time estimates and exit probabilities.}
On $\{\zeta_r\le t\}$, continuity of the paths gives $t\wedge\zeta_r=\zeta_r$ and $|Y_M(\zeta_r)|=r$. Fix any $\mathcal{H}>0$ and apply the lower bound in \eqref{2.58} to obtain
\begin{equation}\label{2.68}
\Psi(\mathcal{H})
\ge \mathbb{E}\Big[\mathbf 1_{\{\zeta_r\le \mathcal{H}\}} V\big(Y_M(\zeta_r)\big)\Big] \ge m r^2\,\mathbb P(\zeta_r\le \mathcal{H}).
\end{equation}
Since $\mathrm{d}\Psi = g(t)\mathrm{d}t$, integrating \eqref{2.66} and dropping the nonpositive term gives
\[
\Psi(\mathcal{H}) \leq \Xi(0) + c_E \int_0^\mathcal{H} \mathfrak{E}(s)\,\mathrm{d}s + c_R \int_0^\mathcal{H} \mathfrak{R}(s)\,\mathrm{d}s
\leq \Xi(0) + d_v \mathcal{H} + \big(c_R + 2c_E \tau e^{c_0 \tau}\big)\int_0^\mathcal{H} \mathfrak{R}(s)\,\mathrm{d}s,
\]
where the second inequality uses \eqref{2.63}. By \eqref{2.60} and the definition in \eqref{2.48} of $\gamma_\tau$, we have $\big[c_R + 2c_E \tau e^{c_0 \tau}\big]\rho_{r,\tau} \leq \beta_{r,\tau}$, so
\begin{equation}\label{2,69}
\Psi(\mathcal{H}) \leq \Xi(0) + D_v \mathcal{H} + \beta_{r,\tau} \int_0^\mathcal{H} \big(\Xi(s) + \Xi(\tau_s)\big)\,\mathrm{d}s.
\end{equation}
By \eqref{2.67},
\[
\int_0^\mathcal{H} \Xi(s)\mathrm{d}s
\leq \Xi(0)\int_0^\mathcal{H} e^{-k_0 s/2} \mathrm{d}s + \frac{2D_v}{k_0} \int_0^\mathcal{H} (1 - e^{-k_0 s/2})\mathrm{d}s \leq \frac{2\Xi(0)}{k_0} +  \frac{2D_v}{k_0} \mathcal{H}
\]
Moreover, for $s\in [j\tau,(j+1)\tau)$ we have $\tau_s = j\tau$, and hence
\[
\int_0^\mathcal{H} \Xi(\tau_s)\mathrm{d}s
\leq \tau\Xi(0)\sum_{j=0}^{\infty} e^{-k_0 j\tau/2} + \frac{2D_v}{k_0} \mathcal{H} = \frac{\tau\Xi(0)}{1 - e^{-k_0 \tau/2}} + \frac{2D_v}{k_0} \mathcal{H}.
\]
Let $\xi = k_0\tau/2$. Since $L_{k_0,\tau} \geq 1+e^\xi$, condition \eqref{2.51} gives $\beta_{r,\tau} \leq k_0/\big[2(1+e^\xi)\big]$. Thus,
\[
\begin{cases}
\beta_{r,\tau} \int_0^\mathcal{H} \Xi(s)\mathrm{d}s \leq \dfrac{1}{1+e^\xi}\Xi(0) +\frac{2D_v}{k_0} \beta_{r,\tau} \mathcal{H} \leq \Xi(0)+\frac{2D_v}{k_0} \beta_{r,\tau} \mathcal{H},\\
\beta_{r,\tau} \int_0^\mathcal{H} \Xi(\tau_s)\mathrm{d}s \leq \dfrac{2\xi}{e^\xi-e^{-\xi}}\Xi(0 )+\frac{2D_v}{k_0} \beta_{r,\tau} \mathcal{H} \leq \Xi(0)+\frac{2D_v}{k_0} \beta_{r,\tau} \mathcal{H}.
\end{cases}
\]
The last inequality follows from $e^\xi - e^{-\xi} = 2\sinh\xi \geq 2\xi$. Hence
\begin{equation}\label{2.70}
\Psi(\mathcal{H})\leq 3\Xi(0)+ \big(1 + \frac{4\beta_{r,\tau}}{k_0}\big)D_v \mathcal{H}
 \le 3\lambda_{\max}(P_\infty)|x|^2 + \big(1 + \frac{4\beta_{r,\tau}}{k_0}\big)D_v \mathcal{H}.
\end{equation}
Combining \eqref{2.68} and \eqref{2.70} gives
\[
\mathbb P(\zeta_r\le \mathcal{H})\le \frac{3\lambda_{\max}(P_\infty)}{m r^2}|x|^2 +\frac{D_v}{m r^2} \big(1 + \frac{4\beta_{r,\tau}}{k_0}\big) \mathcal{H}.
\]
Under \eqref{2.55}, the right-hand side is at most $\eta$, giving $\mathbb P(\zeta_r>\mathcal{H})\ge1-\eta$. Finally, \eqref{2.57} shows that on the event $\{\zeta_r>\mathcal{H}\}$, the solution almost surely exists and remains inside the ball throughout $[0,\mathcal{H}]$. This proves \eqref{2.56}.

\section{Second moments and long-run performance of the ideal linear system}
This chapter considers the case where the drift and diffusion coefficients of the actual system \eqref{2.1} and the prediction model \eqref{2.2} coincide. Under Assumptions \ref{ass:1}--\ref{ass:2}, fix the covariance $\Sigma_v$ of the sampled measurement noise, and select control parameters $T,\tau,G$ satisfying $0<\tau\le T$ and $\alpha_{T,\tau,G}>0$. On this basis, We first derive the augmented second-moment equation and the recursion at sampling times. From the unique steady state of this recursion we construct the periodic steady-state second moment. We then compute the long-run peak mean-square error of the plant state and the long-run average quadratic cost of the closed-loop system.
\subsection{Augmented second-moment equations and sampling recursions}
Let the sampling times be $t_k=k\tau,\quad k=0,1,2,\ldots$. For $t\in[t_k,t_{k+1})$, write $s=t-t_k\in[0,\tau)$. Define the prediction error and the augmented state by
\begin{equation*}
\varepsilon(t) = \bar{X}_T(t) - Y_M(t), \qquad
\zeta(t) = \begin{pmatrix} Y_M(t) \\ \varepsilon(t) \end{pmatrix}.
\end{equation*}
Denote the second moment of the plant state at sampling times by $M_k$ and the augmented second moment in the interior of a sampling interval by $S_k(s)$, so that
\begin{equation}\label{3.1}
M_k = \mathbb{E}\big[Y_M(t_k) Y_M(t_k)^\top\big], \qquad
S_k(s) = \mathbb{E}\big[\zeta(t_k+s)\zeta(t_k+s)^\top\big], \quad 0<s<\tau.
\end{equation}
The predicted state is reset at each sampling time. We therefore use the augmented second moment immediately after the current reset at the left endpoint and immediately before the next reset at the right endpoint,
\begin{equation*}
S_k(0) := \mathbb{E}\big[\zeta(t_k^+)\zeta(t_k^+)^\top\big], \qquad
S_k(\tau) := \mathbb{E}\big[\zeta(t_{k+1}^-)\zeta(t_{k+1}^-)^\top\big].
\end{equation*}
Write $A_\Theta(s):=A+B\Theta(s)$ and $C_\Theta(s):=C+D\Theta(s)$, and set
\begin{equation}\label{3.2}
\begin{aligned}
\mathscr A(s)&=\begin{pmatrix}A_\Theta(s)&B\Theta(s)\\0&A\end{pmatrix}, \quad
\mathscr C(s)&=\begin{pmatrix} C_\Theta(s)&D\Theta(s)\\0&C\end{pmatrix}, \quad
J_Y&=\begin{pmatrix}I_n\\0\end{pmatrix}.
\end{aligned}
\end{equation}
Since $Y_M(t) = J_Y^\top \zeta(t)$, the second moment of the plant state at $t_k+s$ is
\[
M_k(s):=J_Y^\top S_k(s)J_Y=\mathbb{E}\big[Y_M(t_k+s)Y_M(t_k+s)^\top\big],\quad 0\le s\le\tau.
\]
Its trace $\operatorname{tr} M_k(s)=\mathbb{E}|Y_M(t_k+s)|^2$ is the mean-square error of the plant state relative to the origin. Continuity of $Y_M$ at the sampling times gives $M_k(0)=M_k$ and $M_k(\tau)=M_{k+1}$.
\begin{proposition}\label{pro:3.1}
Suppose that Assumption~\ref{ass:1} holds. For any integer $k \geq 0$, the augmented second moment $S_k(s)$ is the unique solution of the following linear matrix initial value problem:
\begin{equation}\label{3.3}
\begin{cases}
\dot{S}_k(s) = \mathscr{A}(s) S_k(s) + S_k(s) \mathscr{A}(s)^\top + \mathscr{C}(s) S_k(s) \mathscr{C}(s)^\top, & 0<s<\tau, \\
S_k(0) = \mathrm{diag}(M_k, \Sigma_v).
\end{cases}
\end{equation}
The second moment of the plant state at sampling times also satisfies
\begin{equation}\label{3.4}
M_{k+1} = J_Y^\top S_k(\tau) J_Y
\end{equation}
\end{proposition}

\noindent\textbf{Proof of Proposition \ref{pro:3.1}.}
By \eqref{2.35}, \eqref{2.36} and \eqref{3.2}, the augmented state on sampling interval $k$ satisfies
\begin{equation*}
\mathrm{d}\zeta(t_k+s)=\mathscr A(s)\zeta(t_k+s) \mathrm{d}s+\mathscr C(s)\zeta(t_k+s) \mathrm{d}W(t_k+s).
\end{equation*}
Applying It\^o's formula to $\zeta(t_k+s)\zeta(t_k+s)^\top$ and taking expectations yields the differential equation in \eqref{3.3}. Immediately after the reset, $\varepsilon(t_k^+) = \bar{X}_T(t_k^+)-Y_M(t_k)=v_k$. By Assumption~\ref{ass:1} and Remark~\eqref{re:2.1}, the current measurement noise $v_k$ has mean zero and is independent of $Y_M(t_k)$, so $\mathbb{E}[Y_M(t_k)v_k^\top] = 0$. Thus
\begin{equation}
S_k(0) =
\begin{pmatrix}
M_k & \mathbb{E}[Y_M(t_k)v_k^\top] \\
\mathbb{E}[v_k Y_M(t_k)^\top] & \mathbb{E}[v_k v_k^\top]
\end{pmatrix}
= \mathrm{diag}(M_k,\Sigma_v).
\end{equation}
Since $\mathscr A(s)$ and $\mathscr C(s)$ are continuous on $[0,\tau]$, this linear initial value problem has a unique solution. Continuity of the plant state at the sampling times also gives
\begin{equation*}
Y_M(t_{k+1}) = Y_M(t_{k+1}^-) = J_Y^\top \zeta(t_{k+1}^-).
\end{equation*}
Using the definition of $S_k(\tau)$ gives
\begin{equation}
M_{k+1} = \mathbb{E}\big[Y_M(t_{k+1}) Y_M(t_{k+1})^\top\big] = \mathbb{E}\big[ J_Y^\top \zeta(t_{k+1}^-) \zeta(t_{k+1}^-)^\top J_Y \big] = J_Y^\top S_k(\tau) J_Y
\end{equation}

\subsection{Steady-state second moments at sampling instants}
Given $\Sigma_v$, Proposition \ref{pro:3.1} determines the recursion from $M_k$ to $M_{k+1}$. To examine its dependence on the initial second moment, write $\alpha = \alpha_{T,\tau,G} > 0$. \eqref{2.29} and \eqref{2.30} imply
\begin{equation}\label{3.7}
P_\infty A_\Theta(s) + A_\Theta(s)^\top P_\infty + C_\Theta(s)^\top P_\infty C_\Theta(s) \leq -\alpha P_\infty, \qquad 0\leq s\leq\tau.
\end{equation}
For any $F\in\mathbb{S}^{n}$, define the weighted nuclear norm by
\begin{equation*}
|F|_{P,\ast} := |P_\infty^{1/2} F P_\infty^{1/2}|_\ast,
\end{equation*}
where $|\cdot|_\ast$ denotes the nuclear norm. If $F\geq0$, then $|F|_{P,\ast}=\operatorname{tr}(P_\infty F)$.
\begin{theorem}\label{thm:3.1}
Suppose that Assumption \ref{ass:1} and \eqref{3.7} hold. The sampled second-moment recursion has a unique steady state $M_\ast\in \mathbb{S}^n_{\ge 0}$. Let $S_\ast$ be the solution of \eqref{3.3} with $M_k=M_\ast$, then
\begin{equation}\label{3.8}
J_Y^\top S_\ast(\tau)J_Y=M_\ast.
\end{equation}
For any $M_0\in \mathbb{S}^n_{\ge 0}$, the sampled second moments $M_k$ satisfy
\begin{equation}\label{3.9}
|M_k-M_\ast|_{P,\ast} \le e^{-\alpha k\tau}|M_0-M_\ast|_{P,\ast},  \qquad k=0,1,2,\dots
\end{equation}
\end{theorem}

\noindent\textbf{Proof of Theorem \ref{thm:3.1}.}
For $U\in\mathbb S_{\ge0}^n$, let $S^U(s)$ denote the solution of \eqref{3.3} with initial value $\operatorname{diag}(U,\Sigma_v)$. Define the one-step map by
\[
\mathcal T(U):=J_Y^\top S^U(\tau)J_Y.
\]
Let $\Phi(s)$ be the matrix solution of the augmented linear stochastic equation on one sampling interval with the identity matrix as its initial value. By It\^o's formula and uniqueness for the matrix initial value problem, $S^{U}(s) = \mathbb{E}\big[\Phi(s)\,\mathrm{diag}(U,\Sigma_v)\,\Phi(s)^\top\big] \geq 0$.
Hence $\mathcal T$ maps $\mathbb{S}^n_{\ge 0}$ into itself.

Take any $U,V\in\mathbb S_{\ge0}^n$. By \eqref{3.2} and uniqueness for the initial value problem,
\[
S^U(s)-S^V(s) = \mathrm{diag}(E(s),0)
\]
where $E(s)$ satisfies
\begin{equation}\label{3.10}
\dot{E}(s)=A_\Theta(s)E(s)+E(s)A_\Theta(s)^\top+C_\Theta(s)E(s)C_\Theta(s)^\top, \qquad E(0)=U-V.
\end{equation}
If $E(0)\geq 0$, equation~\eqref{3.10} preserves positive semidefiniteness. By \eqref{3.7} and cyclic invariance of the trace,
\begin{equation*}
\frac{\mathrm{d}}{\mathrm{d}s}\operatorname{tr}\big(P_\infty E(s)\big)
= \operatorname{tr}\big[\mathcal{M}(s) E(s)\big]
\le -\alpha \,\operatorname{tr}\big(P_\infty E(s)\big).
\end{equation*}
Consequently, $\operatorname{tr}\big(P_\infty E(s)\big) \le e^{-\alpha s}\operatorname{tr}\big(P_\infty E(0)\big)$.

For general symmetric initial data, write $K:=P_\infty^{1/2}E(0)P_\infty^{1/2}=K_+-K_-$, where $K_+$ and $K_-$ denote the positive and negative parts of the matrix, respectively. Set $E_\pm(0):=P_\infty^{-1/2}K_\pm P_\infty^{-1/2}$. Then
\[
\operatorname{tr}\big(P_\infty E_+(0)\big) + \operatorname{tr}\big(P_\infty E_-(0)\big)
= \operatorname{tr}\big(K_+ + K_-\big)
= |K|_\ast = |E(0)|_{P_\ast}.
\]
Let $E_\pm(s)$ denote the solutions with initial data $E_\pm(0)$. Applying the trace bound to each solution and using linearity and the triangle inequality for the weighted nuclear norm yields
\begin{equation}\label{3.11}
|E(s)|_{P,\ast} \le e^{-\alpha s}|U-V|_{P,\ast}, \qquad 0\le s\le \tau.
\end{equation}
Since $\mathcal{T}(U)-\mathcal{T}(V)=E(\tau)$, setting $s=\tau$ gives the one-step estimate
\begin{equation}\label{3.12}
|\mathcal{T}(U)-\mathcal{T}(V)|_{P,\ast} \le e^{-\alpha \tau}|U-V|_{P,\ast}.
\end{equation}
Since $e^{-\alpha\tau}<1$ and $\mathbb{S}^n_{\ge 0}$ is a closed subset of the finite-dimensional normed space $(\mathbb{S}^n,|\cdot|_{P,\ast})$, the contraction mapping theorem gives a unique fixed point of $\mathcal{T}$, denoted by $M_\ast$. Taking $S_\ast=S^{M_\ast}$ yields \eqref{3.8}. Finally, applying the recursion $M_{k+1}=\mathcal T(M_k)$ and iterating the second estimate in \eqref{3.11} gives \eqref{3.9}.

\subsection{Periodic steady-state second moments and mean-square error peaks}
Let $M_\ast$ be the steady-state second moment at sampling times given by Theorem~\ref{thm:3.1}. Within one sampling period, the steady-state second moment of the plant state is
\[
M_\ast(s):=J_Y^\top S_\ast(s)J_Y,\qquad 0\le s\le\tau.
\]
Its trace $\operatorname{tr}M_\ast(s)$ is the steady-state mean-square error at that time. By \eqref{2.34}, the long-run mean-square error of the closed-loop system satisfies
\[
\limsup_{t\to\infty}\mathbb E\lvert Y_M(t)\rvert^2\le R_0,
\qquad
R_0:=\frac{2c_e e^{c_1\tau}\sigma_v^2}{\alpha_{T,\tau,G}\,m}.
\]
\begin{theorem}\label{thm:3.2}
Under the conditions of Theorem \ref{thm:3.1}, we have $M_\ast(0)=M_\ast(\tau)=M_\ast$. Extending $M_\ast(\cdot)$ periodically with period $\tau$ gives the unique periodic steady-state second moment of the plant state. For any $M_0\in\mathbb S_{\ge0}^n$,
\begin{equation}\label{3.13}
\lvert M_k(s)-M_\ast(s)\rvert_{P,\ast}
\le e^{-\alpha(k\tau+s)}\lvert M_0-M_\ast\rvert_{P,\ast},
\qquad k=0,1,\ldots,\quad 0\le s\le\tau .
\end{equation}
Consequently, the long-run peak mean-square error of the closed-loop system equals the maximum steady-state mean-square error over one sampling period,
\begin{equation}\label{3.14}
R_{\text{exact}} := \max_{0\le s\le \tau} \operatorname{tr} M_\ast(s) = \limsup_{t\to\infty} \mathbb{E}|Y_M(t)|^2 \le R_0.
\end{equation}
\end{theorem}

\noindent\textbf{Proof of Theorem \ref{thm:3.2}.}
By $S_\ast(0) = \operatorname{diag}(M_\ast, \Sigma_v)$ and \eqref{3.8}, we have $M_\ast(0)=M_\ast(\tau)=M_\ast$. When the sampled second moment equals its steady-state value $M_\ast$, the augmented second moment immediately after each reset is $\operatorname{diag}(M_\ast,\Sigma_v)$. Therefore $M_\ast(s)$ extends periodically with period $\tau$. Uniqueness follows from the uniqueness of the sampled steady state $M_\ast$ and of the solution to the matrix initial value problem.

In \eqref{3.11}, take the initial data $U=M_k$ and $V=M_\ast$. Then $E(s) = M_k(s) - M_\ast(s)$, so
\[
\begin{aligned}
|M_k(s)-M_\ast(s)|_{P,\ast}
\le e^{-\alpha s}|M_k-M_\ast|_{P,\ast}.
\end{aligned}
\]
Combining this estimate with \eqref{3.9} gives \eqref{3.13}.

Let $r_\ast(s)=\operatorname{tr}M_\ast(s)$. For any $F\in\mathbb{S}^{n}$, cyclic invariance of the trace and duality between the spectral and nuclear norms give
\[
|\operatorname{tr} F|
= \left|\operatorname{tr}\left[P_\infty^{-1}\big(P_\infty^{1/2} F P_\infty^{1/2}\big)\right]\right|
\leq \|P_\infty^{-1}\|_{\mathrm{op}} \|F\|_{P,\ast}
= m \|F\|_{P,\ast}
\]
Equation~\eqref{3.13} yields
\[
\sup_{0\le s\le\tau}
\left|\mathbb E|Y_M(t_k+s)|^2-r_\ast(s)\right|
\le \frac{e^{-\alpha k\tau}}{m}|M_0-M_\ast|_{P,\ast}
\longrightarrow0.
\]
The mean-square error thus converges uniformly over the entire sampling interval to the continuous periodic function $r_\ast$. It follows that
\[
\limsup_{t\to\infty}\mathbb E|Y_M(t)|^2
=\max_{0\le s\le\tau}r_\ast(s)
=R_{\mathrm{exact}}.
\]
Finally, the long-run mean-square bound in Theorem \ref{thm:2.1} gives $R_{\mathrm{exact}}\le R_0$.

\subsection{Long-run average quadratic cost of the closed-loop system}
Using the weight matrices $Q,R$ from Section 2 and the initial state $Y_M(0)=x$, consider the long-run average quadratic cost of the closed-loop system,
\begin{equation}\label{3.15}
\bar J(x)=\lim_{t\to\infty}\frac1{2t}\mathbb E\int_0^t
\bigl[Y_M(r)^\top QY_M(r)+u_M(r)^\top Ru_M(r)\bigr]\,\mathrm{d}r.
\end{equation}
For $r\in[t_k,t_{k+1})$, write $s=r-t_k$. By the control law $u_M(r)=\Theta(s)\bigl(Y_M(r)+\varepsilon(r)\bigr)$, the integrand in \eqref{3.15} can be written as the quadratic form $\zeta(r)^\top W_\ell(s)\zeta(r)$ in the augmented state, where
\begin{equation}\label{3.16}
W_\ell(s)=\begin{pmatrix}
Q+\Theta(s)^\top R\Theta(s)&\Theta(s)^\top R\Theta(s)\\
\Theta(s)^\top R\Theta(s)&\Theta(s)^\top R\Theta(s)
\end{pmatrix}\geq 0.
\end{equation}

\begin{theorem}\label{thm:3.3}
Under the hypotheses of Theorem \ref{thm:3.2}, for any $x\in\mathbb R^n$, the limit of \eqref{3.15} exists and is finite, is independent of the initial state $x$, and this limit equals the average quadratic cost over one sampling period in steady state,i.e.,
\begin{equation}\label{3.17}
\bar J(x)=\frac{1}{2\tau}\int_0^\tau\operatorname{tr}[W_\ell(s)S_\ast(s)]\,\mathrm{d}s.
\end{equation}
where $S_\ast(s)$ is the steady-state augmented second moment determined by Theorem 3.1.
\end{theorem}

\noindent\textbf{Proof of Theorem \ref{thm:3.3}.}
By \eqref{3.16} and the trace identity for quadratic forms, the expected cost over sampling period $k$ is
\[
C_k=\frac12\int_0^\tau
\operatorname{tr}\!\left[W_\ell(s)S_k(s)\right]\,\mathrm{d}s.
\]
In the block identity in the proof of Theorem~\ref{thm:3.1}, take $U = M_k,\, V = M_\ast$ to obtain
\[
S_k(s) - S_\ast(s) = \operatorname{diag}\big(M_k(s) - M_\ast(s), 0\big),\qquad 0\le s \le \tau.
\]
By \eqref{3.13}, the right-hand side converges to zero uniformly in $s$. Since $W_\ell(s)$ is continuous and bounded on $[0,\tau]$, we obtain
\[
C_k\longrightarrow
C_\ast:=\frac12\int_0^\tau
\operatorname{tr}\!\left[W_\ell(s)S_\ast(s)\right]\,\mathrm{d}s
<\infty.
\]
Let $N = \lfloor t/\tau \rfloor,\ h = t - N\tau \in [0,\tau)$. The expected cost over the remaining interval $[N\tau,t]$ is $\mathcal R(t) = \dfrac12 \int_0^h \operatorname{tr}\big[W_\ell(s) S_N(s)\big] \mathrm{d}s$. Since the running cost is nonnegative, $0 \le \mathcal R(t) \le C_N$. Boundedness of $C_N$ gives $\mathcal R(t)/t \to 0$. Using $N/t \to 1/\tau$ and convergence of the Ces\`aro means, we obtain the following limit for the time-averaged cost:
\[
\begin{aligned}
\frac1t\left(\sum_{k=0}^{N-1}C_k+\mathcal R(t)\right)
&=\frac Nt\left(\frac1N\sum_{k=0}^{N-1}C_k\right) +\frac{\mathcal R(t)}t \longrightarrow\frac{C_\ast}{\tau}.
\end{aligned}
\]
Substitution of the expression for $C_\ast$ gives \eqref{3.17}. Since $S_\ast$ is determined by the unique fixed point $M_\ast$, this limit is independent of the initial state $x_0$.

\subsection{Parameter screening based on periodic steady-state second moments}
\begin{algorithm}[H]
\caption{Offline screening of candidate control parameters}\label{alg:2}
\begin{algorithmic}[1]
\Require System matrices $A,B,C,D$, weight matrices $Q,R$, stabilizing solution $P_\infty$ of the algebraic Riccati equation, sampled measurement noise covariance $\Sigma_v$, and a finite candidate set
\[
  \mathcal D=\{(T_i,\tau_i,G_i):0<\tau_i\le T_i,\ G_i\succeq0,\ i=1,\ldots,N_c\}.
\]
\State Set $\mathcal C\gets\varnothing$.
\For{each candidate $(T,\tau,G)\in\mathcal D$}
  \State Obtain the feedback gain $\Theta(s)$, $0\le s\le\tau$, from the finite-horizon Riccati solution for this candidate.
  \State Compute or estimate the decay margin $\alpha_{T,\tau,G}$ in Theorem \ref{thm:2.1}.
  \If{the condition $\alpha_{T,\tau,G}>0$ cannot be verified}
    \State Mark the candidate as \textbf{INCONCLUSIVE} and continue to the next candidate.
  \EndIf
  \State Construct the one-period map $\mathcal T$ for the sampled second moment using Proposition \ref{pro:3.1}. Solve the fixed-point equation $M_\ast=\mathcal T(M_\ast)$.
  \State Solve equation \eqref{3.3} over one period with $S_\ast(0)=\operatorname{diag}(M_\ast,\Sigma_v)$ to obtain $S_\ast(s)$.
  \State Set $M_\ast(s)=J_Y^\top S_\ast(s)J_Y$. Use Theorems \ref{thm:3.2} and \ref{thm:3.3} to compute the long-run peak mean-square error and average quadratic cost,
  \[
    R_{\mathrm{exact}}=\max_{0\le s\le\tau}\operatorname{tr}M_\ast(s),
    \qquad
    \bar J=\frac{1}{2\tau}\int_0^\tau
\operatorname{tr}\!\left[W_\ell(s)S_\ast(s)\right]\,\mathrm{d}s .
  \]
  \State Add $(T,\tau,G)$ and its $M_\ast$, $M_\ast(\cdot)$, $R_{\mathrm{exact}}$, and $\bar J$ to $\mathcal C$.
\EndFor
\If{$\mathcal C=\varnothing$}
  \State Report that no candidate in the current set passed the stability test.
\Else
  \State Report the long-run performance of each candidate in $\mathcal C$ and list all parameter combinations that attain the minimum $\bar J$.
\EndIf
\end{algorithmic}
\end{algorithm}

\section{Numerical experiments}
\subsection{A two-dimensional exact linear benchmark}
Consider a two-dimensional exact linear system driven by one-dimensional Brownian motion, with parameters
\begin{equation}\label{4.1}
\begin{gathered}
A = \operatorname{diag}(0.4,0.2),\quad B = I_2,\quad C = \operatorname{diag}(0.3,0.25),\quad D = \operatorname{diag}(0.15,0.10), \\
Q = R = I_2,\quad G = 0,\quad \tau = 0.2,\quad x = (1,1)^\top.
\end{gathered}
\end{equation}
The ARE and optimal gains are $P_\infty=\operatorname{diag}(1.481057,1.229372)$ and $\Theta_\infty=\operatorname{diag}(-1.497793,-1.244803)$. Assume that the sampled measurement noise has distribution $v_k \sim \mathcal{N}\left(0,\sigma_v^2 I_2/2\right)$
and is independent of the Brownian motion, so $\mathbb E|v_k|^2
=\sigma_v^2$.
\subsubsection{Noisy versus noise-free comparison}\label{subsec:4.1.1}
With the other parameters fixed, take $T=0.5,1,2,3$ and compare the cases without sampling noise ($\sigma_v=0$) and with sampling noise ($\sigma_v=0.1$). Table~\ref{tab:1} gives the normalized second moments at $(H=10)$.
\begin{table}[H]
\centering
\caption{Two-dimensional exact linear benchmark with $H=10$}
\begin{tabular}{ccccc}
\toprule
$T$ & $\varepsilon_{T,\tau,G}$ & $\alpha_{T,\tau,G}$ & No noise ($\mathbb{E}|Y_M(10)|^2/|x|^2$) & With noise ($\mathbb{E}|Y_M(10)|^2/|x|^2$) \\
\midrule
0.5 & 1.154 & $-0.1738$ & $2.409\times 10^{-1}$ & $2.422\times 10^{-1}$ \\
1.0 & 0.5891 & 0.9907 & $5.506\times 10^{-6}$ & $8.789\times 10^{-4}$ \\
2.0 & 0.08584 & 1.928 & $2.271\times 10^{-9}$ & $1.046\times 10^{-3}$ \\
3.0 & 0.009941 & 2.055 & $7.564\times 10^{-10}$ & $1.075\times 10^{-3}$ \\
\bottomrule
\end{tabular}
\label{tab:1}
\end{table}

\begin{figure}[H]
    \centering
    \includegraphics[width=1\linewidth]{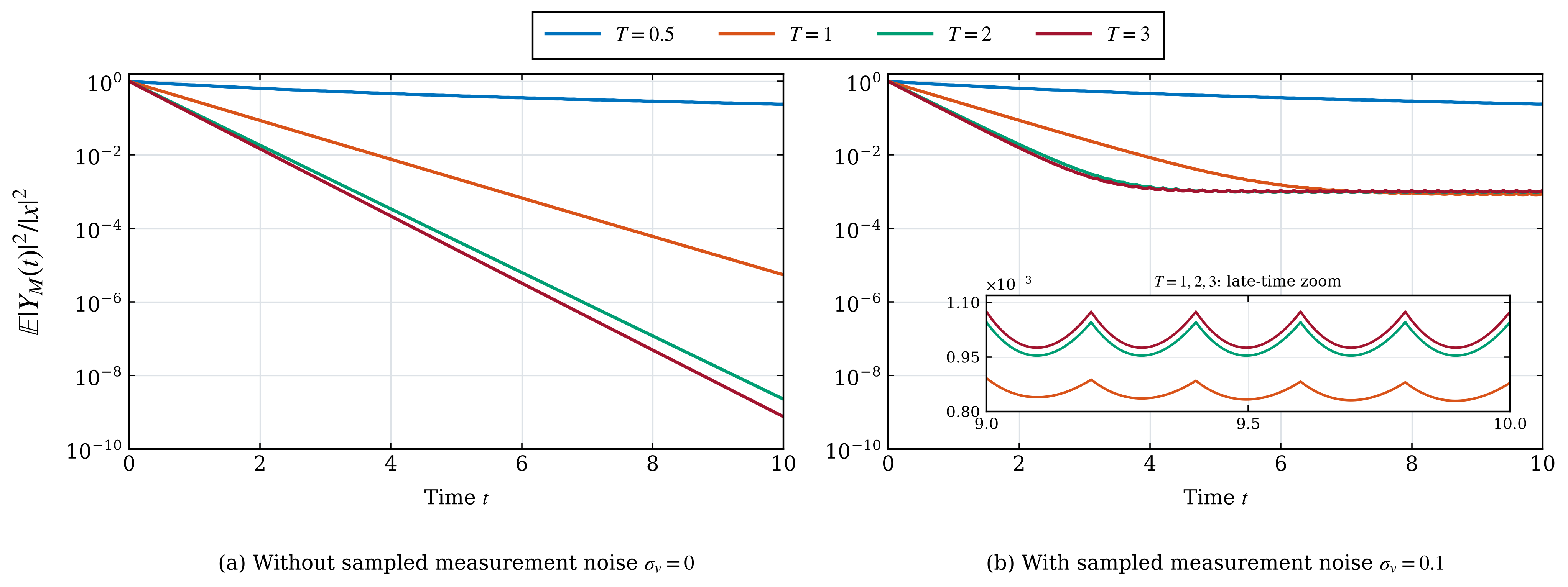}
    \caption{Normalized second moments with and without sampling noise under different prediction horizons}
    \label{fig:1}
\end{figure}
Figure \ref{fig:1} shows that, for the chosen prediction horizons, increasing $T$ accelerates the transient decay of the second moments. With sampling noise, the second moments for $T=1,2,3$ approach nonzero periodic steady states. Their normalized steady-state peaks increase with $T$. For $T=0.5$, the sufficient condition of Theorem~\ref{thm:2.1} is not met, although the normalized second moment still decreases slowly over $[0,H]$.

\subsubsection{Steady-state performance comparison and parameter selection}
Use the system matrices in \eqref{4.1}, denoted by $A,B,C,D$, and the weights $Q,R$. Fix the sampled measurement noise level at $\sigma_v=0.1$ and take
\[
T\in \{0.5,1,2,3\},\quad \tau\in \{0.05,0.1,0.2\},\quad G\in \{0,0.5P_\infty,P_\infty\}.
\]
Algorithm \ref{alg:2} tests all $36$ candidates. Of these, $35$ satisfy $\alpha_{T,\tau,G}>0$. The remaining candidate is $(T,\tau,G)=(0.5,0.2,0)$. Table~\ref{tab:2} gives the results for $6$ representative candidates, including the steady-state second moment at sampling times $M_\ast$, the long-run peak mean-square error $R_{\mathrm{exact}}$, and the long-run average quadratic cost $\bar J$.
\begin{table}[H]
\centering
\caption{Comparison of simulation results under different parameters}\label{tab:2}
\begin{tabular}{ccccc}
\toprule
No. & $(T,\tau,G)$ & $M_\ast$ & $R_{\text{exact}}$ & $\bar{J}$ \\
\midrule
1 & $(1,0.2,0)$ & $\operatorname{diag}(1.09684\times 10^{-3},\,6.50012\times 10^{-4})$ & $1.74685\times 10^{-3}$ & $5.36826\times 10^{-3}$ \\
2 & $(2,0.2,0)$ & $\operatorname{diag}(1.27334\times 10^{-3},\,8.18690\times 10^{-4})$ & $2.09203\times 10^{-3}$ & $9.62062\times 10^{-3}$ \\
3 & $(0.5,0.1,0)$ & $\operatorname{diag}(9.33755\times 10^{-4},\,2.59916\times 10^{-4})$ & $1.19367\times 10^{-3}$ & $1.98402\times 10^{-3}$ \\
4 & $(0.5,0.05,0)$ & $\operatorname{diag}(4.57261\times 10^{-4},\,1.40577\times 10^{-4})$ & $5.97838\times 10^{-4}$ & $1.76546\times 10^{-3}$ \\
5 & $(1,0.2,0.5P_\infty)$ & $\operatorname{diag}(1.23758\times 10^{-3},\,7.82799\times 10^{-4})$ & $2.02038\times 10^{-3}$ & $8.74172\times 10^{-3}$ \\
6 & $(1,0.2,P_\infty)$ & $\operatorname{diag}(1.30826\times 10^{-3},\,8.49566\times 10^{-4})$ & $2.15783\times 10^{-3}$ & $1.04517\times 10^{-2}$ \\
\bottomrule
\end{tabular}
\end{table}
Among all $35$ candidates that pass the test, Algorithm \ref{alg:2} selects the following parameters by minimizing the long-run average quadratic cost:
\[
(T,\tau,G)=(0.5,0.05,0),\qquad
\bar J=1.76546\times10^{-3}.
\]
This candidate has the lowest cost among those that pass the test. Relative to the baseline $(1,0.2,0)$, its long-run average quadratic cost is approximately $67.11\%$ lower. In the same candidate set, the smallest peak is attained at $(1,0.05,0)$, with $R_\mathrm{exact}
=5.20208\times 10^{-4}$.

\subsection{Stability comparison under global model mismatch}
For the global model mismatch case in Theorem \ref{thm:2.2}, consider
\begin{equation}
\mathrm{d}Y = \big[(-0.1 + L)Y + u \big ]\mathrm{d}t + (Y + 0.5u)\mathrm{d}W.
\end{equation}
The plant satisfies \eqref{2.43}--\eqref{2.44} with mismatch bound $L$. Set $(T,\tau,G,Q,R)=(3,0.2,0,1,1)$ and $x=1$, and reset the predictor to $Y_M(k\tau)+v_k$ at each sampling time. We compare $\sigma_v=0$ and $\sigma_v=0.1$, with independent, identically distributed noise samples drawn from $\mathcal{N}(0,\sigma_v^2)$. For each $L$, let $M_k$ denote the sampled second moment and $M_\ast(L)$ its steady-state value. Define the computed second-moment exponent by
\[
\lambda_{\mathrm{comp}}(L):=\frac1\tau
\log\frac{M_1-M_\ast(L)}{M_0-M_\ast(L)}.
\]
Thus, if $\lambda_{\mathrm{comp}}(L)<0$, the second moment $M_1$ after one sampling period is closer than the initial second moment $M_0$ to the steady-state value $M_\ast(L)$. Table \ref{tab:3} lists the stability criterion coefficient $\mu_{L,T,\tau}$, the computed second-moment exponent $\lambda_{\mathrm{comp}}(L)$, and the normalized second moments at $H=10$ under different mismatch levels.
\begin{table}[H]
\centering
\caption{Comparison with and without sampling noise under global model mismatch ($H=10$).}
\label{tab:3}
\begin{tabular}{ccccc}
\toprule
$L$ & $\mu_{L,T,\tau}$ &  $\lambda_{\mathrm{comp}}(L)$ & No noise: $\mathbb{E}|Y_M(10)|^2/|x|^2$ & With noise: $\mathbb{E}|Y_M(10)|^2/|x|^2$ \\
\midrule
0      & $-1.217$ & $-2.436$ & $2.642\times 10^{-11}$ & $3.878\times 10^{-3}$ \\
0.005  & $-0.385$ & $-2.424$ & $2.966\times 10^{-11}$ & $3.897\times 10^{-3}$ \\
0.006  & $-0.092$ & $-2.422$ & $3.036\times 10^{-11}$ & $3.900\times 10^{-3}$ \\
0.0075 & $0.426$  & $-2.418$ & $3.143\times 10^{-11}$ & $3.906\times 10^{-3}$ \\
0.020  & $8.482$  & $-2.389$ & $4.199\times 10^{-11}$ & $3.954\times 10^{-3}$ \\
\bottomrule
\end{tabular}
\end{table}

When $L=0,0.005,0.006$, we have $\mu_{L,T,\tau}<0$, by Theorem \ref{thm:2.2} the closed-loop system is globally practically mean-square exponentially stable. As the mismatch level increases, $\mu_{L,T,\tau}>0$ increases gradually. When $L=0.0075,0.020$ the sufficient condition of Theorem \ref{thm:2.2} is no longer satisfied, while $\lambda_{\mathrm{comp}}(L)$ remains negative.

\subsection{Finite-horizon local stability of nonlinear systems under sampling noise}
Consider
\begin{equation}\label{4.3}
\mathrm{d}Y = \left(-\frac{1}{10}Y + u + 2Y^3\right)\mathrm{d}t + \left(Y + \frac{1}{2}u + \frac{1}{2}Y^2\right)\mathrm{d}W(t),
\end{equation}
with

\begin{figure}[H]
    \centering
    \includegraphics[width=1\linewidth]{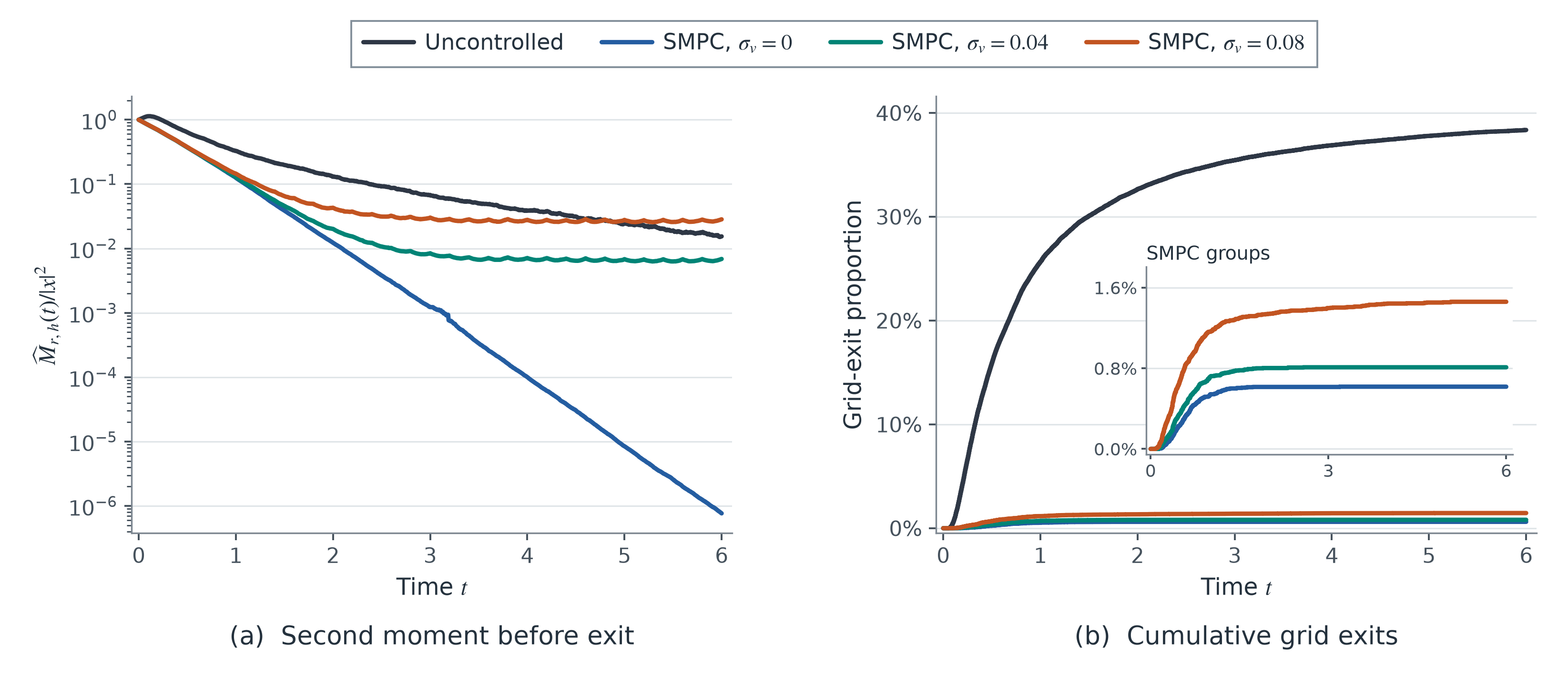}
    \caption{Nonlinear stress test results}
    \label{fig:2}
\end{figure}

$A = -0.1,\quad B = 1,\quad C = 1,\quad D = 0.5,\quad Q = R = 1,\quad P_\infty = 1,\quad \Theta_\infty = -1.2,\quad \alpha_\infty = 2.44.$ Since $2A + C^2 = 0.8 > 0$, the uncontrolled linearized system is mean-square unstable. For the stress test, take
\[
G = 0,\quad T = 3,\quad \tau = 0.2,\quad x = 0.3,\quad r = 0.8,\quad H = 6,\quad h = 0.005,\quad N = 40000.
\]
With these parameters, the gain error and decay margin satisfy
\[
\varepsilon_{T,\tau,G} \le 2.26508 \times 10^{-3},\quad \alpha_{T,\tau,G} \ge 2.43456 > 0
\]
We simulate the plant using the Euler--Maruyama method and the predictor using the exponential Euler method. We compare the uncontrolled case ($u\equiv0$) with three SMPC groups ($\sigma_v=0,0.04,0.08$), using $N=40\,000$ independent paths per group. On each controlled path, the plant and predictor use the same Brownian increments. At each sampling time the predictor is reset to $Y_M(k\tau)+v_k$, where the samples $v_k$ are independent, identically distributed according to $\mathcal N(0,\sigma_v^2)$, and independent of the Brownian motion $W$. Figure~\ref{fig:2} shows the normalized pre-exit second moment and the cumulative proportion of paths with a grid exit. Table~\ref{tab:4} gives the corresponding intervals at $H= 6$ with confidence level $95\%$.

For a general grid trajectory, let $\zeta_{r,h}: =\inf\{t_n=nh:|Y_n|\ge r\}$, where $\inf\varnothing=\infty$. Let $\zeta_{r,h}^{(i)}$ denote its realization on path $i$. Define
\[
\widehat M_{r,h}(t_n)
=\frac{1}{N}\sum_{i=1}^N\mathbf{1}_{\{t_n<\zeta_{r,h}^{(i)}\}}|Y_n^{(i)}|^2,
\qquad
\widehat p_{r,h}(t_n)=\frac1N\sum_{i=1}^N\mathbf{1}_{\{\zeta_{r,h}^{(i)}\le t_n\}}.
\]

\begin{table}[H]
\centering
\caption{Grid exits and normalized pre-exit second moments for stress test with $\mathcal H=6$}
\label{tab:4}
\begin{tabular}{cccc}
\toprule
Group & Grid exits & Wilson interval for $p_{r,h}(6)$ & $\widehat{M}_{r,h}(6)/|x|^2$ (normal interval) \\
\midrule
No control & $15343/40000$ & $38.358\% \ [37.882\%,\,38.835\%]$ & $1.539\times 10^{-2} \ [1.390,\,1.688]\times 10^{-2}$ \\
$\sigma_v=0$ & $247/40000$ & $0.618\% \ [0.545\%,\,0.699\%]$ & $7.658\times 10^{-7} \ [6.677,\,8.639]\times 10^{-7}$ \\
$\sigma_v=0.04$ & $324/40000$ & $0.810\% \ [0.727\%,\,0.903\%]$ & $6.859\times 10^{-3} \ [6.646,\,7.073]\times 10^{-3}$ \\
$\sigma_v=0.08$ & $584/40000$ & $1.460\% \ [1.347\%,\,1.582\%]$ & $2.831\times 10^{-2} \ [2.736,\,2.926]\times 10^{-2}$ \\
\bottomrule
\end{tabular}
\end{table}
At $\mathcal H=6$, the cumulative grid exit proportion for the uncontrolled group is $38.358\%$. Across the three SMPC groups, as the sampling noise standard deviation increases from $0$ to $0.04$ and $0.08$, this proportion rises from $0.618\%$ to $0.810\%$ and $1.460\%$, respectively.

We now check whether the stress test parameters satisfy the local conditions of Theorem \ref{2.3}. Using $q=3$, $C_q=2$, and $p=m=1$ and the verified bounds $M_\Theta\le1.198610$ and $\alpha_{T,\tau,G}\ge2.43456$ in \eqref{2.52} gives the following rounded values.
\[
\kappa_q^+ = 0, c_{\mathrm{rem}} = 759.112, c_E = 8.3632, c_R = 24.2016, \gamma_r = 31.7214,\Gamma_{\rm nl}(\tau)=7.7056\times10^5.
\]
Since $r \mapsto \beta_{r,\tau} L_{k_0,\tau}$ is continuous and nondecreasing, define
\[
r_{\mathrm{cert}} := \sup\left\{ r \in (0,1] : \beta_{r,\tau} L_{k_0,\tau} \le k_0/2 \right\}
\]
For $q=3,\beta_{r,\tau} = \Gamma_{\mathrm{nl}}(\tau)(r^2 + r^4)$, \eqref{2.55} gives only $r_{\rm cert}=5.54597\times10^{-4}$. The nonlinear remainder terms in this example depend solely on the plant state. On $|Y|<r$, we have $|R_b|^2 + |R_\sigma|^2
\leq (4r^4+1/4 r^2)|Y|^2$. Applying this estimate in \eqref{2.64} gives $h_v=0$, $\widetilde\beta_{r,\tau}=\gamma_\tau(4r^4+r^2/4)$, $\widetilde D_v=c_Ee^{c_0\tau}\sigma_v^2
=15.8607\sigma_v^2$. Using $\tilde{\beta}_{r,\tau} = \gamma_\tau \tilde{\rho}_{r,\tau}$ in the same scalar condition yields $r_{\rm cert}^{\rm sharp}=0.148605$. The pair $(x,r)=(0.3,0.8)$ lies outside the certified local region. Table~\ref{tab:4} shows the observed behavior for this uncertified parameter pair.

To examine behavior in the certified region, we use the verified parameters $(x,r)=(0.015,0.14)$ and $\eta=0.05$ and compare the three noise levels $\sigma_v=0$, $5\times10^{-4}$, and $10^{-3}$. At the highest noise level $\sigma_v=10^{-3}$ and the longest horizon $\mathcal H=6$, we have $r=0.14<r_{\mathrm{cert}}^{\mathrm{sharp}}$ and $x=0.015<x_{\rm cert}(0.05,0.14,6)=0.01654$.
Hence, in all three groups, the probability of remaining throughout $[0,6]$ in the interval $(-r,r)$ is at least $95\%$. Table~\ref{tab:5} reports results for the same paths at $\mathcal H=3,6$. When $\sigma_v=10^{-3}$, the upper bound on the continuous-time exit probability increases from $3.8495\%$ to $4.2552\%$ as the horizon increases.
\begin{table}[H]
\centering
\caption{Normalized pre-exit second moments and continuous-time exit probability bounds}
\label{tab:5}
\begin{tabular}{ccccc}
\toprule
& \multicolumn{2}{c}{$\mathcal{H}=3$} & \multicolumn{2}{c}{$\mathcal{H}=6$} \\
\cmidrule(lr){2-3} \cmidrule(lr){4-5}
$\sigma_v$ & $\widehat{M}_{r,h}(3)/|x|^2$ & Exit probability bound & $\widehat{M}_{r,h}(6)/|x|^2$ & Exit probability bound \\
\midrule
$0$ & $6.588\times 10^{-4}$ & $3.4439\%$ & $4.318\times 10^{-7}$ & $3.4439\%$ \\
$5\times 10^{-4}$ & $1.103\times 10^{-3}$ & $3.5453\%$ & $4.310\times 10^{-4}$ & $3.6467\%$ \\
$10^{-3}$ & $2.413\times 10^{-3}$ & $3.8495\%$ & $1.723\times 10^{-3}$ & $4.2552\%$ \\
\bottomrule
\end{tabular}

\smallskip
{\footnotesize By $\mathcal H=6$, no grid exits were observed among the $40\,000$ paths in any group.\par}
\end{table}

\end{document}